\documentclass[11pt]{article}
\usepackage{mymacros}
\usepackage{mhequ}

\usepackage{soul}
\usepackage{enumitem}

\newcommand{\CL}{\mathcal{L}}
\newcommand{\CA}{\mathcal{A}}
\newcommand{\CE}{\mathcal{E}}
\newcommand{\CC}{\mathcal{C}}
\def\CD{\mathcal{D}}
\newcommand{\CH}{\mathcal{H}}
\newcommand{\CF}{\mathcal{F}}
\newcommand{\CS}{\mathcal{S}}
\newcommand{\CM}{\mathcal{M}}
\newcommand{\CX}{\mathcal{X}}
\newcommand{\CB}{\mathcal{B}}
\newcommand{\CY}{\mathcal{Y}}

\newcommand{\GFF}{\textup{GFF}}
\newcommand{\scal}[1]{\langle #1 \rangle}

\newcommand{\bfM}{\mathbf{M}}
\newcommand{\mrd}{\mathop{}\!\mathrm{d}}
\newcommand{\TV}{\mathrm{TV}}
\newcommand{\Lip}{\mathrm{Lip}}

\newcommand{\eps}{\epsilon}
\newcommand{\mfC}{\mathfrak{C}}
\newcommand{\mfS}{\mathfrak{S}}
\newcommand{\mfK}{\mathfrak{K}}

\newcommand{\mfm}{\mathfrak{m}}
\newcommand{\bmu}{\boldsymbol{\mu}}
\newcommand{\sfM}{\mathsf{M}}

\usepackage{stmaryrd}

\title{Langevin dynamics for weighted exponential models in the $L^1$ regime}

\author{Ilya Chevyrev
\footnote{SISSA (International School for Advanced Studies). E-mail: {\tt ichevyrev@gmail.com}}  \and  Michael Hofstetter\footnote{University of Vienna. E-mail: {\tt michael.hofstetter@univie.ac.at}} }

\begin{document}

\maketitle

\begin{abstract}
We construct global pathwise solutions to Langevin equations for weighted exponential models on the two-dimensional torus in the full subcritical (i.e. $L^1$) regime $|\alpha|<\sqrt{8\pi}$, allowing charges of both signs and arbitrary (possibly negative) mass. For each $\delta>0$, we introduce a state space of distributions embedded in $C^{-\delta}$ on which the solutions form a time-homogeneous Markov process. Our state space is stable by shifts in $L^M$ for sufficiently large $M$ and contains almost every realisation of the Gaussian free field. We prove convergence of suitably regularised solutions in $C_t C^{-\delta}_x$, almost surely and in $L^p(\mathbb{P})$ for suitable $p>1$. Our proof uses the Da Prato--Debussche decomposition into a linear process and a remainder. We construct an enhanced Polish state space on which the linear process has continuous paths and is strong Markov. Our main contribution is a deterministic global well-posedness theory for the remainder in $C_tL^M_x$, with stability under weak convergence of the driving Gaussian multiplicative chaos measures in suitable Besov spaces. The proof uses Kato's inequality, exponential Orlicz estimates, and compactness arguments.
\end{abstract}

\textbf{MSC Classification:} 60H17, 60J25, 35K58

\tableofcontents

\section{Model and main results}

We consider dynamical weighted exponential models, formally given by the stochastic PDE on $\R_+\times\T^2$
\begin{equation}\label{eq:shg_langevin}
\partial_t \Phi
=
(\Delta-\mfm) \Phi
-
\int_{\R}\alpha\!\wick{e^{\alpha\Phi}}\nu(\mrd\alpha)
+\xi,
\end{equation}
where $\mfm\in\R$, $\Phi$ is a real distribution-valued process, and $\xi$ is a
space-time white noise on $\R_+\times\T^2$ with covariance
\begin{equation}\label{eq:wn_covar}
\E[\xi(t,x)\xi(s,y)]=2\delta(t-s)\delta(x-y).
\end{equation}
We fix throughout a finite positive Borel measure
$\nu$ on $[-\overline\alpha,\overline\alpha]$ for some $\overline\alpha\in(0,\sqrt{8\pi})$.
The upper bound on $\overline\alpha$ represents the full subcritical (i.e. $L^1$) regime.

\begin{example}\label{ex:sinhGordon}
For $\alpha\in(0,\sqrt{8\pi})$, the choice
\(
\nu=\delta_\alpha+\delta_{-\alpha}
\)
yields
\[
-\int_{\R}\beta\!\wick{e^{\beta\Phi}}\nu(\mrd\beta)
=
-\alpha\!\wick{e^{\alpha\Phi}}
+ \, \alpha\!\wick{e^{-\alpha\Phi}}\;,
\]
which is the sinh-Gordon nonlinearity in our normalisation.
The even simpler choice $\nu = \delta_\alpha$ yields the single-charge exponential model.
\end{example}

Here $\wick{e^{\alpha\Phi}}$ formally denotes the Wick ordered exponential with respect to the mean-zero massless Gaussian free field.
We give meaning to \eqref{eq:shg_langevin} through the convergence of a
regularised and renormalised equation in Theorem~\ref{thm:main} below.

\begin{definition}[Regularisation and renormalisation]\label{not:wick}
Fix a non-negative spatial mollifier $\rho\in C^\infty_c(\R^2)$ of integral one
with Fourier transform satisfying the assumptions of \cite[Hypothesis~1]{Hoshina_23_L1}; in particular $\rho$ is symmetric.
Write $\rho^\eps(x)=\eps^{-2}\rho(x/\eps)$ and
$\xi^\eps=\xi*\rho^\eps$, where convolution is in space.
Throughout the article we use
the dyadic regularisation scales
\begin{equation}\label{eq:dyadic_scales}
\eps_n=2^{-n},\qquad n\in\N,
\end{equation}
and every limit $\eps\downarrow0$ is understood along this sequence.
For $\alpha\in\R$, define
\begin{equation}\label{eq:wick_renormalisation}
\chi^\eps(\alpha)
:=
\frac{\alpha^2}{2}\E_{X_0\sim\nu_\GFF}[(X_0*\rho^{\eps})(0)^2]
=
\frac{\alpha^2}{4\pi}\log(1/\eps) + O(1),
\end{equation}
where $\nu_\GFF$ is the massless mean-zero Gaussian free field (GFF) on $\T^2$.
\end{definition}

The main result of this note is the following  Theorem \ref{thm:main}, which constructs a canonical Markov
process $\Phi$ associated to \eqref{eq:shg_langevin}
and shows convergence of the
regularised and renormalised equations.
For $\delta>0$, let $C^{-\delta}$ denote the closure of smooth functions in
$B^{-\delta}_{\infty,\infty}(\T^2)$.

\begin{theorem}\label{thm:main}
In the setting above, denote
\begin{equation}\label{eq:gamma_definition}
\gamma=\frac{\overline\alpha^2}{4\pi}\in(0,2).
\end{equation}
Fix $p\in(1,2)$ and $\kappa>0$ satisfying \eqref{eq:GMC_constraint},
and let $\delta>0$.  Choose $M\in[2,\infty)$ satisfying both
\eqref{eq:M_choice} and $M>2/\delta$.
There is a set of distributions $\mfS\subset C^{-\delta}$, defined in
Definition \ref{def:state},
for which $\mfS+L^M(\T^2) = \mfS$,
and which has the
following property.
Fix $\varphi\in\mfS$.
Then the solutions to
\begin{equation}\label{eq:regularised_full_equation}
\partial_t\Phi^{\varphi,n}
=
(\Delta-\mfm)\Phi^{\varphi,n}
-
\int_{\R}\alpha
 e^{\alpha\Phi^{\varphi,n}-\chi^{\eps_n}(\alpha)}\nu(\mrd\alpha)
+\xi^{\eps_n}\;,
\qquad
\Phi^{\varphi,n}_0=\varphi^n:= \varphi*\rho^{\eps_n}\;,
\end{equation}
converge as $n\to\infty$ almost surely in \(C(\R_+,C^{-\delta})\) equipped with uniform convergence on compacts, and for all $T\in\N$ in
$L^p(\P;C([0,T],C^{-\delta}))$ to a limit $\Phi^\varphi$ for which, almost surely,
$\Phi^\varphi_t\in\mfS$ for all $t\in[0,T]$.
The limit $\Phi^\varphi$ is a time-homogeneous Markov process with values in $\mfS$.
\end{theorem}

The proof of Theorem \ref{thm:main} appears at the end of Section \ref{sec:Markov_construction}
following the definition of the Markov process in \eqref{eq:Phi_varphi_def} and Lemma~\ref{lem:init_condition_S}.

\begin{remark}\label{rem:regularised_mild}
It is standard that, for every $\varphi\in C^{-\delta}$, there exists a unique mild solution in \(C(\R_+\times\T^2)\) to \eqref{eq:regularised_full_equation}, see Lemma \ref{lem:Phi_varphi_n} below.
\end{remark}

\subsection{Method of proof}

Our starting point is the Da Prato--Debussche decomposition $\Phi=X+u$, where $X$
solves the linear stochastic equation $\partial_t X = (\Delta-\mfm) X + \xi$ and $u$ solves a deterministic
parabolic equation driven by  Gaussian multiplicative chaos
measures $\bmu=(\mu_\alpha)_{\alpha\in\supp\nu}$, see
\eqref{eq:DPD}.

\textbf{Remainder.}
We first describe our treatment of the remainder $u$, which is done in Section \ref{sec:remainder} and which is the main novelty of this work.
Given suitable driving measures $\bmu = (\mu_\alpha)$,
our analysis of $u$ is entirely deterministic.
Our main result in Section \ref{sec:remainder} is Theorem \ref{thm:remainder}, which shows existence, uniqueness and stability with respect to $\bmu$ of solutions to the remainder equation for initial data in $L^M$ for all sufficiently large $M>1$.
A crucial feature of Theorem \ref{thm:remainder}, which separates it from previous works, is that the remainder equation with initial data in $L^M$ is globally well-posed in $C_t L^M_x$, which allows us to restart the remainder from the same space.
This is a key ingredient in the construction of the Markov process $\Phi$ in Theorem \ref{thm:main}.

We point out that, close to criticality, the equation for $u$ is ill-posed from the perspective of Schauder estimates, and part of our
work is to identify a notion of solution based on Besov duality which makes sense for singular driving measures $\bmu$, see Definition \ref{def:solution}.
However, like earlier works on these models that we discuss below, our approach avoids more sophisticated singular SPDE techniques like regularity structures \cite{Hairer14}, paracontrolled calculus \cite{GIP15}, or similar.

The basic tool in our analysis of $u$ is a suitable version of Kato's inequality (Lemma \ref{lem:Kato}),
combined with the monotonicity of $r\mapsto\alpha e^{\alpha r}$ for
every $\alpha\in\R$.
For solutions driven by the same $\bmu$, Kato's inequality readily implies
uniqueness and stability estimates with respect to the initial condition
(see Proposition~\ref{prop:uniqueness} and Lemma~\ref{lem:initial_stability}).

The main consequence of Kato's inequality that we exploit is an exponential Orlicz bound for the
remainder $u$ (Lemma~\ref{lem:Orlicz_bound}).
Suppose for the moment that the initial condition of $X$
has law $\nu_\GFF$ and is independent of $\xi$.
If $\supp\nu\subset(-\alpha_0,\alpha_0)$, where $\alpha_0^2=8\pi/(3+2\sqrt{2})$,
 and $u_0\in L^\infty$, then
$u\in L^\infty([0,T]\times\T^2)$ almost surely
(see \cite{Oh_Robert_Wang_21_GMC} for the single-charge case).
For $\nu=\delta_\alpha$ with $\alpha>\alpha_0$, however, we expect the solution
of $\partial_t v=\Delta v-\mu_\alpha$ with $v_0=0$ to be unbounded on
$[0,T]\times\T^2$ almost surely. This suggests that $u$ is also unbounded close to criticality.
Our exponential Orlicz bound shows that instead one does have $u \in L^\infty_t \exp(L_x)$ throughout the subcritical regime whenever $u_0\in\exp(L)$.
(We could avoid working with exponential Orlicz spaces by instead working in $L^M$ for $M$ sufficiently large, but our analysis suggests that the exponential Orlicz bound is the natural one for the remainder.)

The Orlicz estimate is complemented by energy estimates and a basic entropy bound in Lemma~\ref{lem:entropy_bound}, which controls
$
 \int
 |\alpha u|e^{\alpha u}\mrd\mu_\alpha\nu(\mrd\alpha)
$.
The entropy bound gives uniform
integrability of the nonlinear forcing with respect to the driving GMC
measures, allowing one to pass to the limit as the driving measures vary.

\textbf{Linear solution.}
In Section~\ref{sec:linear_state_space} we analyse the linear solution $X$ and
the associated charge-indexed family of GMC measures $\bmu=(\mu_\alpha)$
constructed in Definition~\ref{def:linear_state_space}.
It turns out that for the exponential Orlicz estimates described above, it is important to distinguish between small and large charges,
since improved regularity for small charges allows us to throw away the (good-signed) non-linearity $-\alpha e^{\alpha u}$, which becomes less useful as $\alpha\to 0$.
In Remark~\ref{rem:charge_integrated_GMC} we apply the spatial GMC estimates
of \cite[Theorem 2.1]{Hoshina_23_L1} at each fixed time.
While \cite[Theorem 2.1]{Hoshina_23_L1} does not directly yield sufficiently strong bounds in the small charge region,
we use Gaussian hypercontractivity to strengthen it (essentially removing the restriction $p<2$ in their notation).

The main contribution of Section \ref{sec:linear_state_space} is to construct a Polish state space
$\mfC\subset C^{-\delta}$ whose topology records the convergence of the
regularised GMC families, see Definition \ref{def:linear_state_space}.
Using conditional
expectation estimates, we show that $X$ has continuous paths in $\mfC$ and
is strong Markov (Theorem~\ref{thm:linear_markov_C}).
The definition of $\mfC$ is inspired by a similar state space for $P(\Phi)$ models introduced in \cite{ChandraChevyrev2026},
although it requires a stronger Cauchy property for the regularised sequences (namely \eqref{eq:C_GMC_uniform_tail}).
Moreover our proof that $X$ has continuous sample paths in $\mfC$ is novel and is rather general.
Combining the Markov property of $X$ with the global well-posedness of the remainder equation in $C_t L^M_x$, we obtain a Markov process $\Phi$ on the state space $\mfS = \mfC + L^M$.

\subsection{Relation to previous works}
\label{sec:related_works}

Stochastic PDEs with exponential interactions as in \eqref{eq:shg_langevin} have been studied at varying degrees of generality.
The most relevant works for comparison to our results are
\cite{MR4238209,Hoshina_23_L1,Oh_Robert_Wang_21_GMC,Kusuoka_Nagoji_25_weighted_exp}.\footnote{The parabolic equations in
\cite{MR4238209,Hoshina_23_L1,Oh_Robert_Wang_21_GMC,Kusuoka_Nagoji_25_weighted_exp}
have linear drift $\frac12(\Delta-1)$, unit-covariance white noise,
and a renormalisation analogous to \eqref{eq:wick_renormalisation} with respect to the massive GFF.
The time change $t\mapsto2t$ gives our drift with $\mfm=1$ and
noise covariance \eqref{eq:wn_covar}.
For a fixed field, changing the Wick counterterm
from the massive to the massless one amounts in the limit to multiplying
$\nu$ by a bounded strictly positive function of the charge.}

For $\nu=\delta_\alpha$, Hoshino--Kawabi--Kusuoka
\cite[Theorem~1.1]{MR4238209} construct global pathwise solutions in the
$L^2$ regime $\alpha^2<4\pi$, with almost-sure convergence of the
regularised equations in $C([0,T];H^{-\varepsilon})$ for GFF-almost
every initial condition.  Their subsequent work
\cite[Theorem~1.1 and Corollary~1.6]{Hoshina_23_L1} reaches the full range $\alpha^2<8\pi$,
with $\P$-almost-sure convergence in $C([0,T];B^{-\varepsilon}_{r,r})$ for
$1<r<\min\{2,8\pi/\alpha^2\}$ and $\varepsilon>0$ for GFF-almost
every initial condition.
By Corollary~1.6
 of the latter paper, the limit moreover has sample paths in $C_t H^{-\varepsilon}_x$.

Oh--Robert--Wang \cite{Oh_Robert_Wang_21_GMC} study parabolic and hyperbolic stochastic equations with a single exponential interaction ($\nu=\delta_\alpha$).
For the parabolic equation, they prove local well-posedness for general coupling (i.e. general non-linearity $\lambda\alpha \wick{e^{\alpha\Phi}}$ with $\lambda\in\R$)
in the range $\alpha^2<\alpha_0^2 = 8\pi/(3+2\sqrt{2})$, using Schauder estimates and a fixed-point argument.
Apart from the endpoints $\pm\alpha_0$, this is precisely the range in which
$u$ is expected to be in $L^\infty$ for GFF initial data and bounded $u_0$.
In the defocusing single-charge case (corresponding to $\nu=\delta_\alpha$ in our setting), they exploit the sign of the nonlinearity to obtain global well-posedness in the larger range $\alpha^2<4\pi$, using energy estimates and compactness.
Our approach also exploits the sign structure through Kato's inequality, but replaces the pointwise bounds available for a single defocusing exponential by an exponential Orlicz estimate. This allows us to treat general weighted interactions throughout the full subcritical range $\overline\alpha^2<8\pi$.
For small charges we derive the necessary stochastic estimates by
Gaussian hypercontractivity in Remark~\ref{rem:charge_integrated_GMC}.

General weighted exponential models of the form \eqref{eq:shg_langevin} were studied by
Kusuoka--Nagoji \cite[Theorem~1.1]{Kusuoka_Nagoji_25_weighted_exp}.
They
prove almost-sure convergence in $C([0,T];H^{-\beta})$ for
$\overline\alpha^2<4\pi$ and $\beta\in(\overline\alpha^2/(4\pi),1)$, with initial
data given by a massive GFF plus an $H^{2-\beta}$ perturbation.
By \cite[Remark~1.4]{Kusuoka_Nagoji_25_weighted_exp},
their results also apply in the full $L^1$ (subcritical) regime when the
charges have a single sign.

Compared to these previous works, we  are able to handle interactions
with both signs in the full subcritical range $\overline\alpha^2<8\pi$.
By Remark~\ref{rem:charge_integrated_GMC}, $\nu_{\GFF}(\mfC)=1$,
so Theorem~\ref{thm:main} applies to $x+u_0$ for GFF-almost every $x$
and every $u_0\in L^M$,
covering the GFF-type initial data of \cite{Hoshina_23_L1, Kusuoka_Nagoji_25_weighted_exp}.
Indeed, the laws of the massive and massless GFFs with spatial average fixed
to zero are mutually absolutely continuous on $\T^2$.  The spatial average
of a full massive GFF can be absorbed into $u_0$ since constants belong to $L^M$ on the torus.
More notably, we show global well-posedness for the remainder equation in $C_tL^M_x$ with initial data in $L^M_x$, so we are able to restart the equation.
This leads to a simplified, direct construction of a Markov process,
avoiding the need to identify the limit with a Dirichlet-form diffusion as in \cite{Hoshina_23_L1, Kusuoka_Nagoji_25_weighted_exp}.
We additionally establish
convergence of the full solution in negative
H\"older spaces of the expected regularity (i.e. in $C_t C^{-\delta}_x$ for any $\delta>0$, which is the space in which the linear solution $X$ takes values)
and with $L^p(\P)$ convergence in Theorem~\ref{thm:main}.

\paragraph{Other related works}
A PDE approach
to dynamical Liouville on the sphere and torus was initiated in \cite{Garban_2020_dynamical_Liouville}, exploiting positivity
and space-time GMC estimates.
Global Liouville dynamics (the massless $\mfm=0$ single charge case $\nu=\delta_\alpha$ together with
curvature coupling and vertex insertions needed to define a normalizable Liouville measure)
in the $L^2$ regime was constructed in
\cite{ORTW_20_Liouville}
together with a proof of
invariance on closed Riemannian surfaces
under suitable parameter restrictions.
Elliptic stochastic quantisation for
exponential interactions in a (strict) subset of the subcritical regime was studied in \cite{MR4415393,BarashkovDeVecchi2021Elliptic,GHR_25_correlations_exponential}.
Finally, we mention the upcoming work \cite{Cannizzaro_Lyapunov} where the authors use Lyapunov functions to establish uniform-in-time bounds on the stochastic (Langevin) dynamics of the exponential model with a small positive drift on the torus.
These works on geometric, equilibrium, and coercivity questions are complementary to the a priori bounds and stability results for the Langevin dynamics considered here.

\subsection{Notations and conventions}

We normalise $\T^2$ to have unit volume $|\T^2|=1$.
Let $B^{\kappa}_{p,q}(\T^2)$ denote the (inhomogeneous) Besov space of order $\kappa\in\R$ and integrability indices $p,q\in[1,\infty]$.
Use the shorthand $H^s = B^s_{2,2}$ for the Sobolev space of order $s\in\R$.
Note that $H^1(\T^2) = B^{1}_{2,2}(\T^2)$
has norm given by $\|f\|_{H^1}^2 = \|f\|_{L^2}^2 + \|\nabla f\|_{L^2}^2$.
We frequently use notation like $C_t L^p_x$ and $L^2_t H^1_x$ to mean $C([0,T];L^p(\T^2))$ and $L^2([0,T];H^1(\T^2))$ respectively for some $T>0$, and similarly for other spaces.
We write $f_t = f(t)$ for a function $f$ on an interval of time $I\subset\R$.

Denote $\R_+ = [0,\infty)$ and $\N = \{1,2,\ldots\}$.
For $x\in\R$ we write $x^+=\max\{x,0\}$ and $x^-=\max\{-x,0\}$.

\section{The enhanced linear state space}\label{sec:linear_state_space}

We realise space-time white noise on \(\R_+\times\T^2\) on a fixed
probability space \((\Omega,\CF,\P)\), and denote by
\((\CF_t^0)_{t\geq0}\) its natural filtration.  When comparing different
initial conditions, all corresponding linear solutions and GMC approximations
are driven by the same white noise.
We choose the probability space so that
\(\CF\) is countably generated; this ensures separability of
Bochner spaces $L^p(\P, E)$ for $p\in [1,\infty)$ whenever $E$ is separable.

To solve the equation, we use the Da Prato--Debussche decomposition
$\Phi=X+u$, where
\begin{equation}\label{eq:DPD}
\CL X=\xi,\qquad
\CL u=-\int_{\R}\alpha e^{\alpha u}\mu_\alpha\nu(\mrd\alpha).
\end{equation}
Here we denote $\CL=\partial_t-\Delta+\mfm$.
We further write \(
\CA=\Delta-\mfm
\)
and keep track of the initial condition $x\in\CS'(\T^2)$ of $X$ by writing
\begin{equation}\label{eq:linear_solution}
 X^x_t=e^{t\CA}x+\int_0^t e^{(t-r)\CA}\xi(\mrd r).
\end{equation}
Recalling the dyadic scales \(\eps_n=2^{-n}\) from
\eqref{eq:dyadic_scales},
we define for $\alpha\in\R$
\begin{equation}\label{eq:linear_charge_GMC}
 \mu_\alpha^{x,n}
 =\exp\big({\alpha(X^x*\rho^{\eps_n})-\chi^{\eps_n}(\alpha)}\big)\mrd t\mrd x,
 \qquad
 \bmu^{x,n}
 :=(\alpha\mapsto\mu_\alpha^{x,n}),
\end{equation}
so that $\mu_\alpha^{x,n}$ are positive (random) measures on $\R_+\times\T^2$ and $\bmu^{x,n}$ is a family of measures indexed by $\alpha$.
The measures \(\mu_\alpha\) in \eqref{eq:DPD} are then formally given by the limit $\mu_\alpha^x = \lim_{n\to\infty} \mu_\alpha^{x,n}$, and are the Gaussian multiplicative chaos (GMC) measures.
We make precise below the sense in which the limit holds.

In this section we consider the linear process $X$ and construct a Polish state
space on which it is a (strong) Markov process with continuous sample paths, see Theorem \ref{thm:linear_markov_C}.

Fix for the rest of the article $p\in(1,2)$ and $\kappa>0$ satisfying
\begin{equation}\label{eq:GMC_constraint}
1<p<2/\gamma,
\qquad
\gamma(p-1)<\kappa<2/p',
\end{equation}
where $\gamma$ is defined in \eqref{eq:gamma_definition} and
\[
p'=p/(p-1)>2
\]
is the H\"older conjugate of $p$.  For any $p$ satisfying the first condition
in \eqref{eq:GMC_constraint}, there exists $\kappa$ satisfying the second
condition because $\gamma(p-1)<2/p'$ is equivalent to $p<2/\gamma$.
The bounds \(p<2/\gamma\) and \(\gamma(p-1)<\kappa\) are the subcriticality conditions for the GMC measures.
The upper bound \(\kappa<2/p'\) is needed for the remainder estimates in
Section~\ref{sec:remainder}.  For the stochastic estimates of this section the weaker
upper bound $\kappa<1$ suffices.

Fix also an auxiliary cutoff $a>0$ such that
\begin{equation}\label{eq:small_charge_cutoff}
 \frac{3a^2}{4\pi}<\frac{\kappa}{2}
\end{equation}
and define
\begin{equation}\label{eq:mfK_def}
\mfK_0=\{\alpha\in\supp\nu:|\alpha|\leq a\},
 \qquad
 \mfK_1=\{\alpha\in\supp\nu:|\alpha|>a\}.
\end{equation}
Write $\nu_i=\nu|_{\mfK_i}$ and $\bmu_i=\bmu|_{\mfK_i}$
for $i=0,1$.
The small-charge norm below uses fourth-order time integrability and
$B^{-\kappa/2}_{4,4}$ spatial regularity.  The condition
\eqref{eq:small_charge_cutoff} ensures the corresponding fourth-moment
GMC estimates.  The inequality $\kappa<1$, which follows from
\eqref{eq:GMC_constraint}, will ensure bounded heat potentials.

For $\sigma\in\R$ and $q\in[1,\infty]$, we use the shorthand
\begin{equation}\label{eq:E_def}
 E_{\sigma,q}([0,T])=L^q([0,T];B^\sigma_{q,q}(\T^2))
\end{equation}
and drop reference to $[0,T]$ when it is clear from context.
We identify a finite positive measure $\lambda$ on $[0,T]\times\T^2$
with $v\in E_{\sigma,q}$ if
\begin{equation}\label{eq:test_def}
 \int_{[0,T]\times\T^2}\phi(t,x)\lambda(\mrd t,\mrd x)
 =\int_0^T\scal{v_t,\phi(t,\cdot)}\mrd t
\end{equation}
for every smooth $\phi$ on the closed cylinder $[0,T]\times\T^2$, including $\phi$ which
do not vanish at $0$ or $T$.  Taking $\phi(t,x)=g(t)$ shows that the
time marginal of $\lambda$ is $\scal{v_t,1}\mrd t$.  In particular,
$\lambda$ gives zero mass to every time slice, including both endpoints.

For $T>0$, set
\begin{equation} \label{eq:charge_enhancement_space}
     \begin{aligned}
 \CE_T^0&=L^p\bigl(\nu_0;E_{-\kappa/2,4}\bigr),
 &\CE_T^1&=L^p\bigl(\nu_1;E_{-\kappa,p}\bigr),\\
 \CE_T&=\CE_T^0\times\CE_T^1,
 &\|\bmu\|_{\CE_T}
   &=\|\bmu_0\|_{\CE_T^0}+\|\bmu_1\|_{\CE_T^1},\\
 \CC_T&=c(\CE_T),
 &\CH_T&=L^p(\P;\CC_T).
     \end{aligned}
\end{equation}
We identify a pair in $\CE_T$ with its charge-indexed family on
$\mfK_0\cup\mfK_1$.
If $\nu_i=0$, we treat the corresponding factor as the zero space.
Here $c(\CE_T)$ denotes the Banach space of convergent
$\CE_T$-valued sequences with the supremum norm.
Both factors of $\CE_T$ are separable and reflexive, thus so is $\CE_T$. Moreover $\CC_T$ is separable and so is $\CH_T$ because $(\Omega,\CF,\P)$ is countably generated.

Since $p<2$ and $\kappa>0$, the spatial embedding
$B^{-\kappa/2}_{4,4}\hookrightarrow B^{-\kappa}_{p,p}$ and H\"older's inequality
in time give a continuous inclusion
\begin{equation}\label{eq:charge_enhancement_embedding}
 \CE_T\hookrightarrow L^p(\nu;E_{-\kappa,p}([0,T])),
 \qquad
 \|\bmu\|_{L^p(\nu;E_{-\kappa,p})}
 \lesssim_{p,\kappa,T}\|\bmu\|_{\CE_T}.
\end{equation}
Restriction to a subinterval followed by time translation is a
contraction on each of the two components of $\CE_T$.

For every \(n\) and $x\in\CS'(\T^2)$, the map
\(\supp\nu\ni \alpha\mapsto\mu_\alpha^{x,n} \in C([0,T]\times\T^2)\) is continuous \(\P\)-a.s. (we identify \(\mu_\alpha^{x,n}\) with its density here)
and thus \(\bmu^{x,n}\) is a strongly measurable $\CE_T$-valued random variable on $(\Omega,\CF,\P)$.

\begin{definition}\label{def:linear_state_space}
Let $\delta>0$.
Define \(\mfC\subset C^{-\delta}\) as the set of \(x\in C^{-\delta}(\T^2)\) such that,
for every \(T\in\N\),
\begin{equation}\label{eq:enhancement_sequence}
 \bfM_T(x):=\bigl(\bmu^{x,n}\bigr)_{n\geq1}
 \in\CH_T.
\end{equation}
In other words, $x\in\mfC$ if and only if for every \(T\in\N\),
\begin{equation*}
 \E\Big[
 \sup_{n\geq1}
 \|\bmu^{x,n}\|_{\CE_T}^p
 \Big]<\infty
\end{equation*}
and
\begin{equation}\label{eq:C_GMC_uniform_tail}
 \lim_{n\to\infty}\E\Big[
 \sup_{k,\ell\geq n}
 \|\bmu^{x,k}-\bmu^{x,\ell}\|_{\CE_T}^p
 \Big] = 0\;.
\end{equation}
In particular, if \(x\in\mfC\), then there is an element $\bmu^x = (\mu_\alpha^x)_{\alpha\in\supp\nu}\in L^p(\P;\CE_T)$ such that
\begin{equation*}
 \bmu^{x,n}\to\bmu^x
 \quad\text{almost surely and in }L^p(\P;\CE_T).
\end{equation*}
(As usual in a Bochner space, the family \(\alpha\mapsto\mu_\alpha^x\) is understood up to
\(\nu\)-a.e. equality.)
\end{definition}

\begin{remark}\label{rem:compatible_horizons}
The limits $\bmu^x$ are compatible under changes of $T$, in the sense that if $\bar T<T$, then $\bmu^x$ restricted to $[0,\bar T]$ is the same as the limit obtained by considering the sequence $\bmu^{x,n}$ in $\CE_{\bar T}$.
\end{remark}

The limit \(\bmu^x\) has a representative for which
\(\mu_\alpha^x\) is a positive locally finite measure for \(\nu\)-almost every
\(\alpha\).  Indeed, from convergence in \(\CE_T\) one may pass to a
subsequence which converges in \(E_{-\kappa,p}([0,T])\) for
\(\nu\)-almost every \(\alpha\).  Positivity is closed under distributional
convergence, while finiteness follows by testing against the constant
function $1$ and Besov duality.

\begin{remark}
\label{rem:charge_integrated_GMC}
It is not a priori clear that $\mfC$ is non-empty.
However, one can show that the massless mean-zero GFF gives full measure to $\mfC$, i.e. \(
 \nu_{\GFF}(\mfC)=1
\).
In fact, consider $x$ with law $\nu_{\GFF}$ and independent of $\xi$.
To see that $x\in\mfC$ almost surely, it suffices to show that, for $T\in\N$, there exist constants
\(C,c>0\), depending on \(T,p,\kappa,\overline\alpha,a,\mfm,\nu(\R)\)
and the mollifier $\rho$, such
that
\begin{align}
 \sup_{n\geq1}
 \E\|\bmu^{x,n}\|_{\CE_T}^p&\leq C,
 \label{eq:charge_GMC_uniform_bound}\\
 \E\|\bmu^{x,n+1}-\bmu^{x,n}\|_{\CE_T}^p
 &\leq Ce^{-cn}.
 \label{eq:charge_GMC_increment_bound}
\end{align}
Consequently,
\begin{equation}\label{eq:charge_GMC_tail_bound}
 \E\Big[
 \sup_{k,\ell\geq n}
 \|\bmu^{x,k}-\bmu^{x,\ell}\|_{\CE_T}^p
 \Big]
 \leq Ce^{-cn}
\end{equation}
after possibly changing \(C,c\).
Here $\E$ denotes expectation over both $x$ and $\xi$.

To prove \eqref{eq:charge_GMC_uniform_bound}-\eqref{eq:charge_GMC_increment_bound},
we apply the spatial GMC argument of
\cite[Theorem~2.1]{Hoshina_23_L1} at each fixed time.
In this argument $\P$ denotes the joint law of $x$ and $\xi$.
Denote $X_t^{x,j} = X_t^x*\rho^{\eps_j}$ and write $K_t(z)=\E[X_t^x(z)X_t^x(0)]$ for the covariance kernel of $X_t^x$ and $K_t^{j,n}(z) = \E[X_t^{x,j}(z)X_t^{x,n}(0)]$ for
the covariance between its regularisations at scales $\eps_j$ and $\eps_n$.
Since $\Delta K_0=1-\delta_0$, \eqref{eq:linear_solution} implies
\[
 K_t=K_0+R_t,\qquad
 R_t=2\int_0^t e^{2r(\Delta-\mfm)}(1-\mfm K_0)\mrd r.
\]
Since $K_0\in C^{-\eps}$ for any $\eps>0$,
heat flow estimates imply $\sup_{t\leq T}\|R_t\|_{C^1}<\infty$.
Thus the two covariance estimates (2.5)-(2.6) of \cite{Hoshina_23_L1}
hold uniformly for $t\leq T$.  In fact, with $d$ denoting the geodesic distance on $\T^2$,
\begin{equation}\label{eq:covar_bound}
 K_t^{j,n}(z)=-\frac1{2\pi}\log\big(d(z,0)\vee\eps_j\vee\eps_n\big)+O(1),
 \qquad
 \|K_t^{j,n+1}-K_t^{j,n}\|_{L^1}\lesssim 2^{-n}.
\end{equation}
The first bound follows readily from the facts that $K_0(z)+(2\pi)^{-1}\log d(z,0)$ is smooth near zero
and $K_t^{j,n}(z) = K_t*\rho^{\eps_j}*\rho^{\eps_n}(z)$,
while the second bound follows readily from $\sup_{t\leq T}\|K_t\|_{W^{1,1}}<\infty$.

Let \(W_n^\alpha(z) =
e^{\alpha X_t^{x,n}(z)
-\frac{\alpha^2}{2}K_t^{n,n}(0)}\) be the Wick exponential of $X_t^x$.
We first extend the spatial GMC estimates of \cite[Theorem~2.1]{Hoshina_23_L1} to higher moments using Gaussian hypercontractivity. Specifically, for all \(q\in(1,\infty)\) and \(s,b>0\) such that
\[
\frac{b^2(q-1)}{4\pi}<s<1\wedge\frac{2}{q'},
\]
we claim that, uniformly in \(t\leq T\) and \(|\alpha|\leq b\),
\begin{equation}\label{eq:GMC_increment_bound}
 \|W_n^\alpha\|_{L^q(\P;B^{-s}_{q,q})}
 +e^{cn}\|W_{n+1}^\alpha-W_n^\alpha\|_{L^q(\P;B^{-s}_{q,q})}\lesssim 1.
\end{equation}
Indeed, consider an auxiliary exponent $p_*$ such that $p_*=q$ if $q<2$ while, if $q\geq 2$, then $p_*<2$ sufficiently close to \(2\) so that
\[
\frac{b^2(q-1)}{4\pi}<s<\frac2{p_*'}.
\]
Set $b_*=b\sqrt{(q-1)/(p_*-1)}$.
Then
\[
 \frac{b_*^2(p_*-1)}{4\pi}=b^2(q-1)/(4\pi)<s<\frac{2}{p'_*}.
\]
By the covariance bounds \eqref{eq:covar_bound},
\cite[Proof of Theorem~2.1 and Remark~2.6]{Hoshina_23_L1} implies \eqref{eq:GMC_increment_bound}
with charge $b_*$ in place of $\alpha$ and exponent $p_*<2$ in place of $q$.
To prove \eqref{eq:GMC_increment_bound} at general charge $\alpha$ and exponent $q$ as above, denote $U_n^\alpha=W_n^\alpha$ or $W_{n+1}^\alpha-W_n^\alpha$.
Remark that Gaussian averaging (via the Mehler operator) with correlation $\alpha/b_*$ maps $U_n^{b_*}$ to
$U_n^\alpha$ and commutes with $\Delta_j$, and that
$|\alpha|/b_*\leq\sqrt{(p_*-1)/(q-1)}\leq 1$ where the last bound is due to $q\geq p_*$.
Hence
\begin{align*}
\|U_n^\alpha\|_{L^q(\mathbb P;B^{-s}_{q,q})}^q
&=\sum_j 2^{-jsq}
\|\Delta_j U_n^\alpha(0)\|_{L^q(\mathbb P)}^q
\leq\sum_j 2^{-jsq}
\|\Delta_j U_n^{b_*}(0)\|_{L^{p_*}(\mathbb P)}^q\\
&\leq\Big(\sum_j 2^{-jsp_*}
\|\Delta_j U_n^{b_*}(0)\|_{L^{p_*}(\mathbb P)}^{p_*}\Big)^{q/p_*}
=\|U_n^{b_*}\|^q_{L^{p_*}(\mathbb P;B^{-s}_{p_*,p_*})}
\end{align*}
from which \eqref{eq:GMC_increment_bound} follows.
In the first bound above we used Gaussian hypercontractivity, in the second we used
\(\ell^{p_*}\hookrightarrow\ell^q\),
and in the equalities we used translation invariance.
In fact, this argument shows that \cite[Theorem~2.1]{Hoshina_23_L1} holds, in its notation, for any $p>1$ and $\alpha^2 < 8\pi$ satisfying \(\frac{\alpha^2(p-1)}{4\pi}<\beta < 1\wedge\frac{2}{p'}\) without the restriction \(p<2\) in its statement.

The density of $\mu_\alpha^{x,n}$ in \eqref{eq:linear_charge_GMC} at time $t$ is
$W_n^\alpha\exp(\alpha^2 R_t^{n,n}(0)/2)$, where $R_t^{n,n} = R_t*\rho^{\eps_n}*\rho^{\eps_n}$.  As $R_t^{n,n}(0)=R_t(0)+O(2^{-n})$
uniformly in $t\leq T$, \eqref{eq:GMC_increment_bound} holds for this
density as well after possibly lowering $c$.
Recalling $\mfK_0,\mfK_1$ from \eqref{eq:mfK_def}, for $\alpha\in\mfK_1$ we take $(q,s,b)=(p,\kappa,\overline\alpha)$.
Then by \eqref{eq:GMC_constraint}
\[
\overline\alpha^2(p-1)/(4\pi)=\gamma(p-1)<\kappa<2/p'<1.
\]
For $\alpha\in\mfK_0$ we take $(q,s,b)=(4,\kappa/2,a)$, for which
\eqref{eq:small_charge_cutoff} and $\kappa<1$ imply $3a^2/(4\pi)<\kappa/2<1$.
In each case we integrate the $q$-th moments in time, use
$L^q(\P)\hookrightarrow L^p(\P)$ since $q\geq p$, and integrate the resulting $p$-th moments
in $\alpha$ against $\nu_i$ on $\mfK_i$.  By the definition \eqref{eq:charge_enhancement_space}
this yields \eqref{eq:charge_GMC_uniform_bound} and \eqref{eq:charge_GMC_increment_bound}.
Summing consecutive differences in $L^p(\P;\CE_T)$ gives
\eqref{eq:charge_GMC_tail_bound}, and Fubini's theorem yields $\nu_{\GFF}(\mfC)=1$.
\end{remark}

\begin{definition}[Metric on \(\mfC\)]\label{def:C_metric}
For \(x,y\in\mfC\), set
\begin{equation}\label{eq:C_metric}
 d_{\mfC}(x,y)
 =1\wedge\|x-y\|_{C^{-\delta}}
 +\sum_{T=1}^\infty 2^{-T}
 \left(1\wedge
 \|\bfM_T(x)-\bfM_T(y)\|_{\CH_T}\right).
\end{equation}
As usual, in the second term, the two linear evolutions are driven by the same white noise.
\end{definition}

We first record a simple fixed-scale continuity statement.

\begin{lemma}\label{lem:fixed_scale_GMC_continuity}
Fix \(T,m\in\N\).
Define the truncated sequence
\[
 \bfM_T^{[m]}(x)
 =\bigl(\bmu^{x,n\wedge m}\bigr)_{n\geq1} \in \CH_T.
\]
Then the map
\[
 C^{-\delta}\ni x\longmapsto \bfM_T^{[m]}(x)
 \in\CH_T,
\]
is continuous.
\end{lemma}

\begin{proof}
Since the tail in \(\bfM_T^{[m]}\) is constant, it suffices to prove that, for every $j\in\N$,
\[
C^{-\delta} \ni x\mapsto \bmu^{x,j} \in L^p(\P;\CE_T)
\]
is continuous.
For fixed $j \in \N$, all objects are continuous and, for every $\alpha$,
$\mu^{x,j}_\alpha \in L^p(\P;E_{-\kappa,p})$ depends continuously on $x$ in the $C^{-\delta}$ topology.
The same argument applies to the small-charge component in
$L^p(\nu_0;E_{-\kappa/2,4})$.
Uniform bounds and dominated convergence therefore give continuity
in both components, hence in $L^p(\P;\CE_T)$.
\end{proof}

\begin{theorem}[Polishness]\label{thm:C_Polish}
The metric space \((\mfC,d_{\mfC})\) is Polish.  The inclusion
\[
 \iota \colon (\mfC,d_{\mfC})\to C^{-\delta}
\]
is continuous, \(\mfC\) is a Borel subset of \(C^{-\delta}\), and the Borel
$\sigma$-algebra induced by \(d_{\mfC}\) agrees with that induced by the topology of \(C^{-\delta}\).
\end{theorem}

\begin{proof}
Consider the embedding
\[
 \iota_0\colon \mfC\to
 C^{-\delta}\times\prod_{T\geq1}\CH_T,
 \qquad
 \iota_0(x)=(x,\bfM_1(x),\bfM_2(x),\ldots),
\]
which is a homeomorphism onto its image once the right-hand side is equipped with the product metric.
The space on the right is moreover Polish.  We show that \(\iota_0(\mfC)\) is closed.
Suppose that
\[
 x_k\to x\quad\text{in }C^{-\delta},
 \qquad
 \bfM_T(x_k)\to Z_T\quad\text{in }\CH_T
\]
for every \(T\geq1\).  Fix \(T,n\in\N\).  Evaluation at the \(n\)-th coordinate
is a bounded linear map
\(\CH_T\to L^p(\P;\CE_T)\), hence
\(
 \bmu^{x_k,n}
 \to (Z_T)_n
\)
in \(L^p(\P;\CE_T)\).
Lemma \ref{lem:fixed_scale_GMC_continuity} implies
\(
 \bmu^{x_k,n}
 \to\bmu^{x,n}
 \quad\text{in }L^p(\P;\CE_T)
\),
thus \((Z_T)_n=\bmu^{x,n}\) for every \(n\).  Since
\(Z_T\in L^p(\P;c(\CE_T))\), the sequence
\((\bmu^{x,n})_{n\geq1}\) converges almost surely in
\(\CE_T\) and has an \(L^p\)-integrable supremum.  Hence \(x\in\mfC\)
and \(Z_T=\bfM_T(x)\).  This proves closedness and therefore
completeness and separability of \((\mfC,d_{\mfC})\).

Continuity of \(\iota\) is immediate from \eqref{eq:C_metric}.
Since \(\mfC\) and \(C^{-\delta}\) are Polish and \(\iota\) is continuous and
injective,
the Lusin--Souslin theorem \cite[Theorem 6.8.6]{Bogachev_2007_measure} implies that \(\iota(\mfC)=\mfC\)
is Borel in \(C^{-\delta}\) and that the inverse of \(\iota\) on its image
is Borel.  This proves the final assertion about Borel $\sigma$-algebras.
\end{proof}

Let \(\vartheta_t\xi\) denote the shifted future noise,
\((\vartheta_t\xi)(r)=\xi(t+r)\), \(r\geq0\).

\begin{lemma}[Restart]\label{lem:linear_restart}
For every \(x\in C^{-\delta}\), \(s,r\geq0\), \(n\in\N\), and
\(\alpha\in\supp\nu\),
\begin{align}
 X^{X_s^x}_r(\vartheta_s\xi)&=X^x_{s+r}(\xi),
 \label{eq:linear_restart}\\
 \mu_\alpha^{X_s^x,n}(r;\vartheta_s\xi)
 &=\mu_\alpha^{x,n}(s+r;\xi),
 \label{eq:GMC_restart}
\end{align}
where the equalities are $\P$-almost sure
and \(\mu_\alpha^{x,n}(r)\) denotes the spatial density of the
regularised spacetime measure at time \(r\)
(well-defined since the regularised densities are continuous in time and smooth in space).
\end{lemma}

\begin{proof}
Identity \eqref{eq:linear_restart} is the semigroup property of \(e^{t\CA}\) together with a
split of the stochastic convolution at time \(s\).
Spatial mollification
commutes with \(e^{t\CA}\), so the definition \eqref{eq:linear_charge_GMC} implies \eqref{eq:GMC_restart}.
\end{proof}

\begin{theorem}\label{thm:linear_markov_C}
For every \(x\in\mfC\), the process \(X^x\) admits a version such that
\begin{equation}\label{eq:C_path_continuity}
 X^x\in C(\R_+;\mfC)
 \qquad\P\text{-almost surely}.
\end{equation}
With this version, \(X\) is a time-homogeneous strong
Markov process on the
Polish space \((\mfC,d_{\mfC})\).
\end{theorem}

\begin{remark}\label{rem:linear_markov_construction}
Our construction is surprisingly general and uses little about the specifics of the stochastic heat equation and GMC.
The main ingredient is that $X$ is Markov and is the same process as what appears in Definition \ref{def:linear_state_space}, and
that the approximations $\bmu^{X^x_s,n}$ are continuous, depend only on the future evolution of $X^x_s$, and satisfy the restart identity \eqref{eq:GMC_restart}.
\end{remark}

\begin{proof}
By usual stochastic convolution estimates and the definition of the little
Besov space \(C^{-\delta}\),
\begin{equation}\label{eq:X_continuity}
 X^x\in C(\R_+;C^{-\delta})
 \quad\text{\(\P\)-almost surely.}
\end{equation}
It remains to prove continuity of every enhancement coordinate \(\bfM_T\).

Fix \(T,\tau\in\N\).  For \(m\in\N\), define the tail oscillation
\begin{equation}\label{eq:GMC_tail_oscillation}
 R_m
 =\sup_{k,\ell\geq m}
 \|\bmu^{x,k}-\bmu^{x,\ell}\|_{\CE_{T+\tau}}^p.
\end{equation}
Since \(\bfM_{T+\tau}(x)\in\CH_{T+\tau}\),
\eqref{eq:C_GMC_uniform_tail} implies
\begin{equation}\label{eq:GMC_tail_L1}
 R_m\to 0\quad\P\text{-almost surely},
 \qquad
 \E R_m\to 0
 \quad\text{as }m\to\infty.
\end{equation}

In what follows, when evaluating \(\bfM_T^{[m]}\) at the
random initial condition \(X_t^x(\omega)\), it is understood as a random variable with respect to the future white noise \(\vartheta_{t}\xi\),
and evaluations of the \(\CH_T\)-norm are likewise taken with respect to \(\vartheta_{t}\xi\).
For each fixed $t\in[0,\tau]$, $X_t^x$ has an $\CF_t^0$-measurable version
by \eqref{eq:linear_solution}, and $\vartheta_t\xi$ is independent of $\CF_t^0$.
Conditionally on \(\CF_t^0\), the restart identity
\eqref{eq:GMC_restart} identifies the future regularised GMC family $\mu_\alpha^{X_t^x,n}$ started
from \(X_t^x\) with the restriction of the original regularised GMC family $\mu_\alpha^{x,n}$
to \([t,t+T]\)
followed by time translation.
Since restriction followed by time translation is a
contraction from \(\CE_{T+\tau}\) to \(\CE_T\),
we have, for $\ell\geq m$ and $t\in [0,\tau]$, almost surely
\begin{equation}\label{eq:conditional_enhancement_bound}
 \|\bfM_T^{[m]}(X_t^x)
      -\bfM_T^{[\ell]}(X_t^x)\|_{\CH_T}^p
    =
    \E[\|\bfM_T^{[m]}(X_t^x;\vartheta_t\xi)
      -\bfM_T^{[\ell]}(X_t^x;\vartheta_t\xi)\|^p_{c(\CE_T)}\mid\CF_t^0]
 \leq Z_t^m := \E[R_m\mid\CF_t^0].
\end{equation}
For each $m\in\N$, $(Z_t^m)_{t\in[0,\tau]}$ is a non-negative martingale
with respect to $(\CF_t^0)_{t\in[0,\tau]}$.
By \eqref{eq:GMC_tail_L1}, there exists an increasing sequence \(m_j\to\infty\) such that
\[
 \E R_{m_j}\leq2^{-3jp}.
\]
Applying Doob's maximal inequality first on finite rational time grids in
\([0,\tau]\), then increasing the grids to all rational times, and using the
continuity of the truncated enhanced paths,
\eqref{eq:conditional_enhancement_bound} yields
\begin{align*}
 &\P\Big(
 \sup_{0\leq t\leq \tau}
 \|\bfM_T^{[m_j]}(X_t^x)
      -\bfM_T^{[m_{j+1}]}(X_t^x)\|_{\CH_T}
 >2^{-j}\Big)
 \leq
 \P\Big(
 \sup_{t\in [0,\tau]\cap\Q}
 Z^{m_j}_t
 >2^{-jp}\Big)
 \leq
 2^{jp}\E R_{m_j}
 \leq 2^{-2jp}.
\end{align*}
The right-hand side is summable in $j$.  Hence, by the Borel--Cantelli lemma, \(\P\)-almost
surely,
\[
 t\mapsto\bfM_T^{[m_j]}(X_t^x)
\]
is uniformly Cauchy on \([0,\tau]\) with values in \(\CH_T\).  Each of
these paths is continuous by Lemma \ref{lem:fixed_scale_GMC_continuity} and \eqref{eq:X_continuity}.
Their uniform limit, say
\([0,\tau]\ni t\mapsto L_T(t)\in\CH_T\), is therefore continuous $\P$-almost surely.

Fix now \(n\in\N\).
Then \(m_j\geq n\) for all sufficiently large \(j\),
and hence
\(
 (\bfM_T^{[m_j]}(X_t^x))_n
 =\bmu^{X_t^x,n}
\).
Passing to the limit in the (bounded) coordinate-evaluation map
\(\CH_T\to L^p(\P;\CE_T)\) yields
\(
 (L_T(t))_n=\bmu^{X_t^x,n}
\).
Taking the countable intersection over \(T,\tau\in\N\), we obtain almost surely,
for all \(t\geq0\) and \(T\in\N\),
\[
 \bfM_T(X_t^x)=L_T(t)\in\CH_T.
\]
Thus \(X_t^x\in\mfC\) for every \(t\geq0\), and for every \(T\in\N\) the map
\[
 \R_+\ni t\mapsto \bfM_T(X_t^x)\in\CH_T
\]
is continuous.  By the summable product metric \eqref{eq:C_metric}, this proves
\eqref{eq:C_path_continuity}.

It remains to prove the Markov property.  The process \(X\) is the usual
Ornstein--Uhlenbeck process and is (strong) Markov on the Polish space
\(C^{-\delta}\).  By Theorem \ref{thm:C_Polish}, \(\mfC \subset C^{-\delta}\) is a
Borel subset and its \(d_{\mfC}\)-Borel $\sigma$-algebra
is the trace of the ambient one.  We have just proved that, when started from any \(x\in\mfC\),
its path remains in \(\mfC\) for all times on an event of probability $1$.
Therefore the ambient transition kernel restricts to a transition kernel on
\(\mfC\) and the (strong) Markov property follows.
This proves the theorem.
\end{proof}

For later use we also record that, for every \(x\in C^{-\delta}\), \(T>0\), and
finite \(r\geq1\),
\begin{equation}\label{eq:linear_mollification_convergence}
 X^{x,\eps}:=X^x*\rho^\eps
 \to X^x
 \quad\text{in }L^r(\P;C([0,T], C^{-\delta}))
\end{equation}
and \(\P\)-almost surely.  This follows from the standard stochastic convolution
estimates and the fact that \(C^{-\delta}\) is the closure of smooth
functions in \(B^{-\delta}_{\infty,\infty}\).

We now define the set on which the nonlinear distribution-valued process is
constructed.

\begin{definition}[Full state set]\label{def:state}
Given $\delta>0$, choose $M\in[2,\infty)$ large enough so that $M>2/\delta$ and
\begin{equation}\label{eq:M_choice}
 M>\frac{2(p'-2)}{2-\kappa p'},
\end{equation}
where the denominator is positive by the final bound in \eqref{eq:GMC_constraint}.
For this $\delta$, let $\mfC$ be as in Definition~\ref{def:linear_state_space} and set
\[
 \mfS=\mfC+L^M(\T^2) \subset C^{-\delta} \;.
\]
\end{definition}

\section{Analysis of the remainder}\label{sec:remainder}

In this section, fix $p \in (1,2),\kappa>0, M \in [2,\infty)$ as in \eqref{eq:GMC_constraint} and
\eqref{eq:M_choice}.
Fix moreover a terminal time $T>0$ and write
\[
 \mfK=\supp\nu \subset [-\overline\alpha,\overline\alpha].
\]
All spaces in time, unless otherwise specified, are defined on $[0,T]$, e.g.\ $C_tL^q_x$ means $C([0,T];L^q(\T^2))$ and $\CM_+$ means the space of
positive finite measures on $[0,T]\times\T^2$.

We use the identification of measures with elements of $E_{\sigma,q}$
on the closed cylinder introduced after \eqref{eq:E_def}.
Recall the two-component space $\CE_T = \CE_T^0\times\CE_T^1$ from \eqref{eq:charge_enhancement_space}.
Our deterministic driver space is
\begin{equation}\label{eq:driver_space}
 \CD_\nu
 =\Bigl\{
 \bmu=(\mu_\alpha)_{\alpha\in \mfK}
 \in\CE_T:
 \mu_\alpha\in\CM_+\text{ for }\nu\text{-a.e. }\alpha
 \Bigr\}.
\end{equation}
It is a closed convex cone in the separable reflexive Banach space
$\CE_T$.
Recall that $p'$ is the H\"older conjugate of $p$.

For $\bmu\in\CD_\nu$, set
\begin{equation}\label{eq:aggregate_measure}
 \bar\mu=\int_\mfK\mu_\alpha\nu(\mrd\alpha),
\end{equation}
where the integral is the Bochner integral in $E_{-\kappa,p}$.
Since $\nu$ is finite, H\"older's inequality implies
\begin{equation}\label{eq:aggregate_measure_bound}
 \|\bar\mu\|_{E_{-\kappa,p}}
 \leq
 \nu(\mfK)^{1/p'}\|\bmu\|_{L^p(\nu;E_{-\kappa,p})}.
\end{equation}
Moreover $\bar\mu$ is a positive finite measure and, by Besov duality,
\begin{equation}\label{eq:driver_TV_bound}
 \int_\mfK\|\mu_\alpha\|_{\TV;T}\nu(\mrd\alpha)
 \lesssim
 \nu(\mfK)^{1/p'}\|\bmu\|_{L^p(\nu;E_{-\kappa,p})}.
\end{equation}

It is convenient to regard $\bmu$ as the finite measure
\begin{equation}\label{eq:joint_driver_measure}
 \sfM_{\bmu}(\mrd\alpha,\mrd r,\mrd x)
 =\nu(\mrd\alpha)\mu_\alpha(\mrd r,\mrd x)
\end{equation}
on $\mfK\times[0,T]\times\T^2$.  Its marginal in the last two variables is
$\bar\mu$.

\begin{lemma}\label{lem:J}
For $\lambda\in\CM_+\cap E_{-\kappa,p}$, there is a unique continuous linear map
\[
J_{\lambda}\colon E_{\kappa,p'}\to L^1(\lambda)
\]
which extends the identity map
$f\mapsto f$ for Lipschitz $f$.
The map satisfies
\begin{equation}\label{eq:J_lambda_bound}
 \scal{\lambda, f} = \int J_{\lambda}f \mrd\lambda\;,\qquad
  \|J_{\lambda}f\|_{L^1(\lambda)}
 \lesssim
 \|\lambda\|_{E_{-\kappa,p}}
 \|f\|_{E_{\kappa,p'}}\;.
\end{equation}
Furthermore, for $\bmu\in\CD_\nu$ there is a unique continuous linear
map
\[
 J_{\bmu}\colon E_{\kappa,p'}
 \to L^1(\sfM_{\bmu})\;,
\]
which extends the map
$f\mapsto[(\alpha,r,x)\mapsto f(r,x)]$ for Lipschitz $f$.
It satisfies
\begin{equation}\label{eq:J_bound}
 \|J_{\bmu}f\|_{L^1(\sfM_{\bmu})}
 \lesssim
 \nu(\mfK)^{1/p'}
 \|\bmu\|_{L^p(\nu;E_{-\kappa,p})}
 \|f\|_{E_{\kappa,p'}}\;.
\end{equation}
Furthermore,
\begin{equation}\label{eq:joint_trace_aggregate_trace}
 (J_{\bmu}f)(\alpha,r,x)
 =(J_{\bar\mu}f)(r,x)
 \qquad \sfM_{\bmu}\text{-a.e.}
\end{equation}
\end{lemma}

\begin{proof}
By approximation, the identity \eqref{eq:test_def} extends from smooth functions to Lipschitz functions. Since \(0<\kappa<1\), the usual first difference characterisation of Besov spaces implies that $\|\,|f|\,\|_{E_{\kappa,p'}} \lesssim \|f\|_{E_{\kappa,p'}}$ uniformly in Lipschitz $f$.
Besov duality thus implies for Lipschitz $f$
\begin{align*}
\int |f| \mrd\lambda
 \lesssim
 \|f\|_{E_{\kappa,p'}}
\|\lambda\|_{E_{-\kappa,p}}\;.
\end{align*}
Density of Lipschitz functions in $E_{\kappa,p'}$ gives the extension $J_\lambda$ and
\eqref{eq:J_lambda_bound}.
For $\bmu\in\CD_\nu$, the existence of $J_{\bmu}$ and \eqref{eq:J_bound} follow from
\begin{equation}\label{eq:J_bound_proof}
 \int_\mfK\int f \mrd\mu_\alpha\nu(\mrd\alpha)
 =
\int f \mrd\bar\mu
\end{equation}
for Lipschitz $f$,
together with \eqref{eq:aggregate_measure_bound} and \eqref{eq:J_lambda_bound} applied with $\lambda=\bar\mu$.
The equality \eqref{eq:J_bound_proof} also shows that
the pullback of $J_{\bar\mu}f$ to the joint space gives
another continuous extension because the marginal of $\sfM_{\bmu}$ is
$\bar\mu$.  Uniqueness therefore gives
\eqref{eq:joint_trace_aggregate_trace}.
\end{proof}

\begin{definition}[Weak solution]\label{def:solution}
Let $\bmu = (\mu_\alpha)_{\alpha\in\mfK}\in\CD_\nu$.  A weak solution to
\begin{equation}\label{eq:u_PDE}
 \CL u
 =-
 \int_\mfK
 \alpha e^{\alpha J_{\bmu}u}
 \mu_\alpha \nu(\mrd\alpha)
\end{equation}
with initial condition $u_0\in L^M(\T^2)$ is an element
\[
 u\in C_tL^M_x\cap E_{\kappa,p'}
\]
such that
\begin{equation}\label{eq:forcing_integrability}
 \int_\mfK\int
 |\alpha|e^{\alpha J_{\bmu}u}
 \mrd\mu_\alpha\nu(\mrd\alpha)<\infty
\end{equation}
and, for all $0\leq s<t\leq T$ and
$\phi\in C^{1,2}([s,t]\times\T^2)$,
\begin{align}
 &\int_{[s,t]\times\T^2}
 u(r,x)(\partial_r+\Delta-\mfm)\phi(r,x)
 \mrd x\mrd r\notag\\
 &\qquad=
 \int_\mfK\alpha
 \int_{[s,t]\times\T^2}
 e^{\alpha J_{\bmu}u(r,x)}
 \phi(r,x)\mu_\alpha(\mrd r,\mrd x)
 \nu(\mrd\alpha)
 +\scal{u_t,\phi_t}_{\T^2}
 -\scal{u_s,\phi_s}_{\T^2}.
\label{eq:weak_solution}
\end{align}
\end{definition}

\begin{remark}\label{rem:abs_cont}
The right-hand side of \eqref{eq:u_PDE} is well-defined as a finite signed measure on \([0,T]\times\T^2\) because the integrand is integrable with respect to the measure $\mu_\alpha(\mrd r,
\mrd x) \nu(\mrd\alpha) = \sfM_{\bmu}(\mrd\alpha,\mrd r,\mrd x)$.
Moreover $\int_\mfK \alpha e^{\alpha J_{\bmu}u} \mu_\alpha \nu(\mrd\alpha)$ is absolutely continuous with respect to \(\bar\mu = \int_\mfK \mu_\alpha \nu(\mrd\alpha)\).
\end{remark}

\begin{lemma}[Mild solution]\label{lem:mild}
Every weak solution satisfies, for $s<t$,
\begin{equation}\label{eq:mild_solution}
 u_t=e^{(t-s)(\Delta-\mfm)}u_s
 +\int_{[s,t]}e^{(t-r)(\Delta-\mfm)}F(\mrd r),
\end{equation}
where
\begin{equation}\label{eq:forcing_measure}
 F
 =-
 \int_\mfK \alpha e^{\alpha J_{\bmu}u}
 \mu_\alpha\nu(\mrd\alpha)
\end{equation}
is a finite signed measure.  The final integral in \eqref{eq:mild_solution} is in $L^1(\T^2)$ and is understood by duality as
\[
 \Big\langle
 \int_{[s,t]}e^{(t-r)(\Delta-\mfm)}F(\mrd r),\psi
 \Big\rangle
 =
 \int_{[s,t]\times\T^2}
 e^{(t-r)(\Delta-\mfm)}\psi(x)\,F(\mrd r,\mrd x).
\]
\end{lemma}

\begin{proof}
Take in \eqref{eq:weak_solution} the solution of the backward heat equation
with a prescribed smooth terminal value.  The integrability
\eqref{eq:forcing_integrability} permits Fubini's theorem and implies
\eqref{eq:mild_solution}.
The fact that the integral in \eqref{eq:mild_solution} is in $L^1$ follows from the fact that the other two terms are.
\end{proof}

\begin{lemma}[Commutativity with Lipschitz functions]\label{lem:commutativity}
Let $G\colon\mfK\times\R\to\R$ be Borel and suppose that
\[
 \sup_{\alpha\in \mfK}\Lip(G(\alpha,\cdot))<\infty,
 \qquad
 \sup_{\alpha\in \mfK}|G(\alpha,0)|<\infty.
\]
Let $\phi\in C^\infty([0,T]\times\T^2)$ and $v\in E_{\kappa,p'}$.
Then
$\alpha\mapsto G(\alpha,v)$ is in
$L^{\infty}(\nu;E_{\kappa,p'})$, and for every
$\bmu\in\CD_\nu$
\begin{equation}\label{eq:charge_dependent_trace}
 \int_\mfK\scal{ \mu_\alpha,\phi G(\alpha,v)}_{E_{-\kappa,p}\times E_{\kappa,p'}}\nu(\mrd\alpha)
 =
 \int \phi G\bigl(\alpha,J_{\bmu}v\bigr)
 \mrd\sfM_{\bmu}.
\end{equation}
In particular, for every $\lambda\in\CM_+\cap E_{-\kappa,p}$ and $F\colon\R\to\R$ Lipschitz,
\begin{equation}\label{eq:charge_independent_trace}
 J_\lambda(\phi F(v)) = \phi F(J_\lambda (v))\;,
 \qquad \lambda\text{-a.e.}
\end{equation}
\end{lemma}

\begin{proof}
For $0<\kappa<1$, composition with a Lipschitz function is continuous on
$E_{\kappa,p'}$
and one has $\|G(\alpha,w)\|_{E_{\kappa,p'}}\lesssim 1+ \|w\|_{E_{\kappa,p'}}$.
This follows from the first-difference characterisation of the Besov space $B^{\kappa}_{p',p'}(\T^2)$
and dominated convergence.
Together with the measurability of $G$, this shows that
$\alpha\mapsto G(\alpha,v)$ belongs to
$L^{\infty}(\nu;E_{\kappa,p'})$.
Now choose
Lipschitz $v_n\to v$ in $E_{\kappa,p'}$.  For every $n$,
\eqref{eq:charge_dependent_trace} is just integration of an ordinary
function.
By the bounds on $G$, the left-hand side converges by Besov duality and dominated convergence,
while the integrand on the right-hand side converges in $L^1(\sfM_{\bmu})$ by
Lemma \ref{lem:J}, which proves \eqref{eq:charge_dependent_trace}.
The identity \eqref{eq:charge_independent_trace}
follows by the same approximation argument.
\end{proof}

A fundamental tool throughout this section is Kato's inequality.
We record the following version of it that will be used in the proof of uniqueness of solutions.
Denote $x^+=\max\{x,0\}$ and $x^-=\max\{-x,0\}$.

\begin{lemma}[Kato's inequality]\label{lem:Kato}
Let $\lambda\in\CM_+\cap E_{-\kappa,p}$ and
$v\in C_tL^1_x\cap E_{\kappa,p'}$.  Suppose that there exists
$h\in L^1(\lambda)$ such that,
in the sense of distributions on $(0,T)\times\T^2$,
\[
 \CL v=h\lambda.
\]
Then $\CL v^\pm$ and $\CL|v|$ are finite signed
measures on $(0,T)\times\T^2$ and, in the sense of measures,
\begin{equation}
 \CL v^+\leq\mathbf1_{\{J_\lambda v>0\}}h\lambda,\qquad
 \CL v^-\leq-\mathbf1_{\{J_\lambda v<0\}}h\lambda,\qquad
 \CL|v|\leq\sgn(J_\lambda v)h\lambda.
\label{eq:Kato}
\end{equation}
\end{lemma}

\begin{proof}
Let $\beta_\eps$ be a smooth convex approximation of
$r\mapsto r^+$ with $\beta_\eps(0)=0$, $\beta_\eps'(r)=0$ for $r\leq0$ and
$\beta_\eps'(r)=1$ for $r\geq\eps$.  Then
\[
 0\leq\beta_\eps'\leq1,\qquad
 \lim_{\eps\downarrow 0}\beta_\eps'(r) = \mathbf1_{\{r>0\}},\qquad
 |\beta_\eps(r)-r\beta_\eps'(r)|\leq\eps.
\]
Let $v_n=\delta_n*v$, where $\delta_n$ is a symmetric, non-negative space-time mollifier
and we extend $v$ by zero outside the domain $[0,T]\times\T^2$.
Fix a non-negative $\phi\in C^\infty_c((0,T)\times\T^2)$.
For all sufficiently large $n$, on the support of $\phi$ we have
\begin{align*}
 \CL\beta_\eps(v_n)
 &=\beta_\eps'(v_n)\CL v_n
 -\beta_\eps''(v_n)|\nabla v_n|^2
 +\mfm\bigl(\beta_\eps(v_n)
       -v_n\beta_\eps'(v_n)\bigr)\leq
 \beta_\eps'(v_n)\delta_n*(h\lambda)
 +C|\mfm|\eps.
\end{align*}
By symmetry of $\delta_n$,
\begin{equation}\label{eq:Kato_test}
\int \beta_\eps'(v_n)\{\delta_n*(h\lambda)\}\phi =
 \int h
(
 \delta_n*(\phi\beta_\eps'(v_n))
 )\mrd\lambda.
\end{equation}
Since $v_n\to v$ in $E_{\kappa,p'}$ and $\beta_\eps'$ is Lipschitz for fixed $\eps$,
continuity of Lipschitz composition for $E_{\kappa,p'}$ and multiplication by $\phi$ gives
\[
 \delta_n*(\phi\beta_\eps'(v_n))
 \to
 \phi\beta_\eps'(v)
 \quad\text{in }E_{\kappa,p'}.
\]
By Lemma~\ref{lem:J} and \eqref{eq:charge_independent_trace}, the factor
multiplying $h$ in \eqref{eq:Kato_test} thus converges in $L^1(\lambda)$ to
$J_\lambda(\phi\beta_\eps'(v))=\phi\beta_\eps'(J_\lambda v)$.
It is bounded by $\|\phi\|_\infty$, so passing to a $\lambda$-a.e. convergent
subsequence and using dominated convergence yields
\[
\scal{ \CL\beta_\eps(v) ,\phi}
 \leq
\scal{  \beta_\eps'(J_\lambda v)h\lambda
 +C|\mfm|\eps,\phi}.
\]
Letting $\eps\downarrow0$ gives the first inequality in \eqref{eq:Kato}
in the sense of distributions.

Denote $D=\mathbf1_{\{J_\lambda v>0\}}h\lambda-\CL v^+$, which is a positive
distribution, hence a positive Radon measure on $(0,T)\times\T^2$.
To conclude that $\CL v^+$ is a finite signed measure,
it remains to prove that $D$ is finite.
Choose time cutoffs $\chi_n\in C_c^\infty((0,T))$ with
$0\leq\chi_n\uparrow1$ and $\|\chi_n'\|_{L^1}\leq2$.  Then
\begin{align*}
 \scal{D,\chi_n}
 &=\int\chi_n\mathbf1_{\{J_\lambda v>0\}}h\mrd\lambda
   +\int_0^T\int_{\T^2}v^+(\chi_n'-\mfm\chi_n)\mrd x\mrd t\\
 &\leq\|h\|_{L^1(\lambda)}+(2+T|\mfm|)\|v\|_{C_tL^1_x}.
\end{align*}
By monotone convergence, $D$ is finite, so $\CL v^+$ is a finite signed measure.
Applying the statement to $-v$ yields the claim for $v^-$.
Adding the two inequalities implies the claim for $|v| = v^+ + v^-$.
\end{proof}

\begin{lemma}[Maximum principle]\label{lem:max_prin}
Suppose $f\in C_tL^1_x$, $f_0=0$, $f\geq0$ Lebesgue-a.e., and $\CL f\leq0$
in the sense of distributions on \((0,T)\times\T^2\).
Then $f=0$ Lebesgue-a.e.
\end{lemma}

\begin{proof}
Set $F(t)=e^{\mfm t}\int_{\T^2}f_t(x)\mrd x$.
For non-negative $\phi\in C_c^\infty((0,T))$, set $\psi(t,x)=e^{\mfm t}\phi(t)$.
Since $\Delta_x\psi=0$ and $(\partial_t-\mfm)\psi=e^{\mfm t}\phi'(t)$, we have
\[
 0\geq\scal{\CL f,\psi}
 =-\scal{f,(\partial_t+\Delta_x-\mfm)\psi}
 =-\int_0^T F(t)\phi'(t)\mrd t
 =\scal{F',\phi}.
\]
Thus $F'\leq0$ in the sense of distributions on $(0,T)$, so $F$ is non-increasing by continuity.
Since $F\geq0$ and $F(0)=0$, it vanishes identically.  Hence $f=0$ Lebesgue-a.e.
\end{proof}

\begin{proposition}[Uniqueness]\label{prop:uniqueness}
Two weak solutions driven by the same
$\bmu\in\CD_\nu$ and with the same initial condition in
$L^M(\T^2)$ coincide.
\end{proposition}

\begin{proof}
Let $u,v$ be two such solutions and put $z=u-v$ and
\[
 g=\alpha\bigl(e^{\alpha J_{\bmu}u}-e^{\alpha J_{\bmu}v}\bigr)
 \in L^1(\sfM_{\bmu}).
\]
By Remark~\ref{rem:abs_cont},
$\CL z=-\int_\mfK g\mu_\alpha\nu(\mrd\alpha)=h\bar\mu$
for some $h\in L^1(\bar\mu)$.
Since $J_{\bar\mu}z=J_{\bmu}u-J_{\bmu}v$ $\sfM_{\bmu}$-a.e. by
\eqref{eq:joint_trace_aggregate_trace} and $r\mapsto\alpha e^{\alpha r}$
is non-decreasing for every $\alpha$, we have
$\sgn(J_{\bar\mu}z)g=|g|$ $\sfM_{\bmu}$-a.e.
and thus
Kato's inequality (Lemma~\ref{lem:Kato}) implies
\[
 \CL|z|\leq\sgn(J_{\bar\mu}z)h\bar\mu
 =-\int_\mfK |g|\mu_\alpha\nu(\mrd\alpha)\leq0.
\]
Since $|z|\in C_tL^1_x$ and $z_0=0$, Lemma~\ref{lem:max_prin} yields $z=0$.
\end{proof}

We next derive estimates first for sufficiently smooth drivers.
Fix for the rest of the section a regularity parameter $\zeta\in (0,1)$. Let
$\CD_\nu^\zeta$ be the set of
$\bmu\in\CD_\nu$ such that
\[
 \mu_\alpha=m_\alpha(t,x)\mrd t\mrd x,
 \qquad m_\alpha\geq0,
\]
with the map $\alpha\mapsto m_\alpha$ in $L^p(\nu;C^\zeta)$.
Since smooth nonnegative functions are dense in
$E_{\sigma,q}\cap\CM_+$ for every $\sigma\in\R$ and
$q\in[1,\infty)$, and the same nonnegative mollifiers
give convergence in both components of $\CE_T$,
the set $\CD_\nu^\zeta$ is dense in $\CD_\nu$
for the norm topology of $\CE_T$.

\begin{remark}\label{rem:J_mu_Holder}
For $\bmu\in\CD_\nu^\zeta$, the density of $\bar\mu$ is bounded by
$\int_\mfK\|m_\alpha\|_\infty\nu(\mrd\alpha)$, which is finite since the map $\alpha\mapsto m_\alpha$ is in $L^p(\nu;C^\zeta)$.
Thus $f\mapsto f$ is well defined and continuous from
$E_{\kappa,p'}$ to $L^1(\bar\mu)$ and coincides with $J_{\bar\mu}$
by Lemma~\ref{lem:J}.  By \eqref{eq:joint_trace_aggregate_trace},
for every $f\in E_{\kappa,p'}$ we therefore have
\begin{equation*}
 (J_{\bmu}f)(\alpha,r,x)=f(r,x)
 \qquad\sfM_{\bmu}\text{-a.e.}
\end{equation*}
\end{remark}

\begin{lemma}[Classical existence]\label{lem:smooth_existence}
Let $\bmu\in\CD_\nu^\zeta$ and
$u_0\in C(\T^2)$.
Then \eqref{eq:u_PDE} has a unique
solution $u\in C([0,T]\times\T^2)$ which is
classical on $(0,T]\times\T^2$.
\end{lemma}

\begin{proof}
Local existence and uniqueness are standard,
as is the existence of a classical derivative in time and two in space on $(0,T]\times\T^2$.
For global existence, write $\mu_\alpha=m_\alpha\mrd t\mrd x$ and
\[
 b(t,x,r)=\int_\mfK\alpha e^{\alpha r}m_\alpha(t,x)\nu(\mrd\alpha).
\]
The map $r\mapsto b(t,x,r)$ is increasing because
$\partial_rb=\int_\mfK\alpha^2e^{\alpha r}m_\alpha\nu(\mrd\alpha)\geq0$.
Kato's inequality (at the classical
level) and monotonicity imply
$
 \CL|u|\leq |b(\cdot,\cdot,0)|
 $.
By the maximum principle, we obtain an a priori bound in $L^\infty$ on $[0,T]$,
from which global existence follows.
\end{proof}

\begin{lemma}[Energy identity]\label{lem:energy}
     In the setting of Lemma \ref{lem:smooth_existence}, for any even integer
     $k\geq2$, one has
\begin{align*}
 \|u_t\|_{L^k}^k
 &=\|u_0\|_{L^k}^k
 -\mfm k\int_0^t\|u_s\|_{L^k}^k\mrd s
 -k(k-1)\int_0^t\int_{\T^2}
 |\nabla u_s|^2u_s^{k-2}\mrd x\mrd s\\
 &\quad
 -k\int_\mfK\int_{[0,t]\times\T^2}
 \alpha e^{\alpha u}u^{k-1}
 \mrd\mu_\alpha\nu(\mrd\alpha).
\end{align*}
\end{lemma}

\begin{proof}
For $0<s<t$, we compute $\partial_r\int_{\T^2}u_r^k(x)\mrd x$ using
the equation, integrate by parts in space and then integrate over $r\in[s,t]$.
Since $k$ is even,
letting $s\downarrow0$ yields the result by continuity and monotone
convergence for the gradient term.
\end{proof}

In the setting of Lemma \ref{lem:energy}, taking $k=2$ implies
\begin{equation}\label{eq:energy_identity}
 \frac12\|u_t\|_{L^2}^2
 +\int_0^t\|\nabla u_s\|_{L^2}^2\mrd s
 =\frac12\|u_0\|_{L^2}^2
 -\mfm\int_0^t\|u_s\|_{L^2}^2\mrd s
 -\int_\mfK\int_{[0,t]\times\T^2}
 \alpha u e^{\alpha u}\mrd\mu_\alpha\nu(\mrd\alpha)\;,
\end{equation}
and since $-xe^x\leq e^{-1}$, we also have
\begin{equation}\label{eq:energy_bound}
 \frac12\|u_t\|_{L^2}^2-\frac12\|u_0\|_{L^2}^2
 +\int_0^t\|\nabla u_s\|_{L^2}^2\mrd s
 \leq
 -\mfm\int_0^t\|u_s\|_{L^2}^2\mrd s
 +e^{-1}\bar\mu([0,t]\times\T^2)\;.
\end{equation}

Since $|x|e^x\leq xe^x+2e^{-1}$, \eqref{eq:energy_identity} also implies

\begin{lemma}[Entropy bound]\label{lem:entropy_bound}
In the setting of Lemma \ref{lem:smooth_existence},
\begin{equation}\label{eq:entropy_bound}
 \int_\mfK\int_{[0,t]\times\T^2}
 |\alpha u|e^{\alpha u}
 \mrd\mu_\alpha\nu(\mrd\alpha)
 \leq
 \frac12\|u_0\|_{L^2}^2
 -\mfm\int_0^t\|u_s\|_{L^2}^2\mrd s
 +2e^{-1}\bar\mu([0,t]\times\T^2).
\end{equation}
\end{lemma}

Let $\exp(L)$ denote the Orlicz space with norm
\begin{equation}\label{eq:exp_L_norm}
 \|f\|_{\exp(L)}
 =\inf\Bigl\{K>0:
 \int_{\T^2}(|f|-R)^+\leq Ke^{-R/K}
 \text{ for every }R\geq0\Bigr\}.
\end{equation}
It is easy to verify that this is indeed a norm, in particular that it satisfies the triangle inequality.
\begin{remark}\label{rem:Luxemburg_norm}
The norm above is equivalent to the usual Luxemburg norm
\[
 \|f\|_{\exp(L),\mathrm{Lux}}
 =
 \inf\Bigl\{\lambda>0:
 \int_{\T^2}\bigl(e^{|f|/\lambda}-1\bigr)\mrd x\leq1
 \Bigr\},
\]
although we do not use the latter here.
More precisely, one can show that
\[
 \|f\|_{\exp(L)}
 \leq
 \|f\|_{\exp(L),\mathrm{Lux}}
 \leq
 2\|f\|_{\exp(L)}\;.
\]

\end{remark}

\begin{remark}\label{rem:Orlicz_lower_semi_cont}
The function $f\mapsto \|f\|_{\exp(L)}$ is lower semi-continuous on $L^1(\T^2)$.
Indeed, if $f_n\to f$ in $L^1(\T^2)$, then, for every $R\geq0$, $z\mapsto (|z|-R)^+$ is Lipschitz, thus
\[
 \int_{\T^2}(|f|-R)^+
 =
 \lim_{n\to\infty}\int_{\T^2}(|f_n|-R)^+\;,
\]
from which lower semi-continuity of $\|\cdot\|_{\exp(L)}$ follows.
\end{remark}

We recall that $\exp(L)\hookrightarrow L^q$ for every $q<\infty$.
See \cite[Section 4.6]{Bennett_Sharpley_88_interpolation} for background on $\exp(L)$.
The following will be useful in estimating the $\exp(L)$-norm of a function.

\begin{lemma}[Orlicz comparison]\label{lem:Orlicz_comparison}
Let $a,K>0$, and let $f,Y,Z$ be measurable functions on $\T^2$,
with $Y,Z\geq0$, $Y\in\exp(L)$ and $Z\in L^1$.
Suppose that, for every $R\geq0$, there is a nonnegative function
$H_R$ such that
\[
 (|f|-R)^+\leq H_R+Y+e^{-aR}Z,
 \qquad
 \int_{\T^2}H_R\mrd x\leq Ke^{-R/K}.
\]
Then
\[
 \|f\|_{\exp(L)}
 \leq K+\|Y\|_{\exp(L)}+a^{-1}+\|Z\|_{L^1}.
\]
\end{lemma}

\begin{proof}
Set $v=(|f|-Y)^+$. Since $Y\geq0$, the assumed bound implies
\[
 (v-R)^+=\bigl((|f|-R)^+-Y\bigr)^+
 \leq H_R+e^{-aR}Z.
\]
Taking $M=K+a^{-1}+\|Z\|_{L^1}$, we obtain
\[
 \int_{\T^2}(v-R)^+\mrd x
 \leq Ke^{-R/K}+\|Z\|_{L^1}e^{-aR}
 \leq Me^{-R/M}.
\]
Thus $\|v\|_{\exp(L)}\leq M$. Since $|f|\leq v+Y$,
we conclude by the triangle inequality.
\end{proof}

Recall the cut-off $a>0$ from \eqref{eq:small_charge_cutoff} and the corresponding partition $\supp\nu =\mfK = \mfK_0\cup \mfK_1$.

\begin{lemma}[Exponential Orlicz bound]\label{lem:Orlicz_bound}
In the setting of Lemma \ref{lem:smooth_existence},
\begin{equation}\label{eq:Orlicz_bound}
 \sup_{t\in[0,T]}\|u_t\|_{\exp(L)}
 \lesssim_{a,p,\kappa,T,\mfm^-,\nu(\mfK)}
 1+\|u_0\|_{\exp(L)}+\|\bmu\|_{\CE_T}.
\end{equation}
\end{lemma}

\begin{proof}
Set $w_t=e^{-\mfm^-t}u_t$.  Then $w_0=u_0$ and
\begin{equation}\label{eq:w_eq}
 (\partial_t-\Delta)w
 =-\mfm^+w
 -\int_\mfK \alpha e^{-\mfm^-t}
 e^{\alpha e^{\mfm^-t}w}\mu_\alpha\nu(\mrd\alpha).
\end{equation}

We first control the small charges.  Define
\[
 f_0(r)=\int_{\mfK_0}|\alpha|\mu_\alpha(r)\nu(\mrd\alpha),
 \qquad
 Y_t=\int_0^t e^{(t-r)\Delta}f_0(r)\mrd r.
\]
Here and below we identify the smooth measures $\mu_\alpha$
with their densities.  In particular, $Y_t\geq0$.
By Minkowski's and H\"older's inequalities in the charge variable,
\[
 \|f_0\|_{E_{-\kappa/2,4}}
 \leq a\nu(\mfK_0)^{1/p'}\|\bmu_0\|_{\CE_T^0}.
\]
For $0<h\leq T$, the heat semigroup satisfies
\[
 \|e^{h\Delta}g\|_\infty
 \lesssim_\kappa
 \bigl(1+h^{-(1+\kappa)/4}\bigr)
 \|g\|_{B^{-\kappa/2}_{4,4}}.
\]
Thus H\"older's inequality in time, with exponents $4$ and $4/3$,
implies
\[
 \|Y_t\|_\infty
 \lesssim_{\kappa,T}
 \left(\int_0^t
   \bigl(1+(t-r)^{-(1+\kappa)/4}\bigr)^{4/3}
   \mrd r\right)^{3/4}
 \|f_0\|_{E_{-\kappa/2,4}}.
\]
The integral is uniformly bounded for $t\in[0,T]$, since
$(1+\kappa)/3<1\Leftrightarrow\kappa<2$ which follows from \eqref{eq:GMC_constraint}.  Hence
\begin{equation}\label{eq:small_charge_potential_bound}
 \sup_{t\in[0,T]}\|Y_t\|_\infty
 \lesssim_{\kappa,T}
 a\nu(\mfK_0)^{1/p'}\|\bmu_0\|_{\CE_T^0}.
\end{equation}

Next fix $R\geq0$.
By \eqref{eq:w_eq} and classical Kato's inequality,
\begin{align}
(\partial_t-\Delta)(w-R)^+
&\leq \int_{\{\alpha\in\mfK:\alpha<0\}}
|\alpha|e^{-|\alpha|R}\mu_\alpha\nu(\mrd\alpha),\label{eq:w_pos}\\
(\partial_t-\Delta)(-w-R)^+
&\leq \int_{\{\alpha\in\mfK:\alpha>0\}}
|\alpha|e^{-|\alpha|R}\mu_\alpha\nu(\mrd\alpha).\label{eq:w_neg}
\end{align}
Indeed, on $\{w>R\}$, $-\mfm^+w$ is non-positive and moreover only charges $\alpha<0$
can contribute positively to the integral in \eqref{eq:w_eq}.
For such charges, since $e^{-\mfm^-r}\leq1$ and
$e^{\mfm^-r}\geq1$, we have
\[
 |\alpha|e^{-\mfm^-r}
 e^{\alpha e^{\mfm^-r}w}
 \leq |\alpha|e^{-|\alpha|R}.
\]
Likewise, on $\{w<-R\}$, the term $\mfm^+w$ in the equation for $-w$ is non-positive and only charges $\alpha>0$ can
contribute positively to the integral with the analogous bound.
Adding together \eqref{eq:w_pos}-\eqref{eq:w_neg} and using
$(w-R)^++(-w-R)^+=(|w|-R)^+$ yields
\begin{equation}\label{eq:Orlicz_Kato_tail}
(\partial_t-\Delta)(|w|-R)^+
\leq\int_\mfK|\alpha|e^{-|\alpha|R}
\mu_\alpha\nu(\mrd\alpha).
\end{equation}

On $\mfK_1$ we have $|\alpha|\geq a$, whereas on
$\mfK_0$ we simply use $e^{-|\alpha|R}\leq1$.
Define, analogously to $f_0$ and $Y_t$,
\[
 f_1(r)=\int_{\mfK_1}|\alpha|\mu_\alpha(r)\nu(\mrd\alpha),
 \qquad
 Z_t=\int_0^t e^{(t-r)\Delta}f_1(r)\mrd r.
\]
Applying the heat equation comparison principle to
\eqref{eq:Orlicz_Kato_tail} and using $w_0=u_0$, we obtain
\begin{equation}\label{eq:Orlicz_tail_comparison}
 (|w_t|-R)^+
 \leq e^{t\Delta}(|u_0|-R)^+
       +Y_t+e^{-aR}Z_t.
\end{equation}

Set $W_t=\int_{\T^2}Z_t\mrd x$.  Since the heat semigroup
preserves spatial integrals,
\[
 W_t=\int_{\mfK_1}|\alpha|
    \int_{[0,t]\times\T^2}
    \mrd\mu_\alpha(r,x)\nu(\mrd\alpha).
\]
Using $|\alpha|\leq\sqrt{8\pi}$, Besov duality against the
constant function $1$, and H\"older's inequality in time and in
$\alpha$, we have
\begin{equation}\label{eq:Orlicz_W_bound}
 \sup_{t\in[0,T]}W_t
 \lesssim_{p,\kappa,T}
 \nu(\mfK_1)^{1/p'}\|\bmu_1\|_{\CE_T^1}.
\end{equation}

For fixed $t\in[0,T]$ and $K>\|u_0\|_{\exp(L)}$, we now apply
Lemma~\ref{lem:Orlicz_comparison} to
\eqref{eq:Orlicz_tail_comparison} with
$H_R=e^{t\Delta}(|u_0|-R)^+$ and $Z=Z_t$.
The heat semigroup preserves spatial integrals, hence
\[
 \int_{\T^2}H_R\mrd x
 =\int_{\T^2}(|u_0|-R)^+\mrd x\leq Ke^{-R/K}.
\]
We thus obtain by Lemma~\ref{lem:Orlicz_comparison}, taking $K\downarrow\|u_0\|_{\exp(L)}$,
\[
 \|w_t\|_{\exp(L)}
 \leq \|u_0\|_{\exp(L)}+\|Y_t\|_{\exp(L)}
       +a^{-1}+W_t
 \lesssim \|u_0\|_{\exp(L)}+\|Y_t\|_\infty
       +a^{-1}+W_t.
\]
The bounds \eqref{eq:small_charge_potential_bound} and
\eqref{eq:Orlicz_W_bound}, together with
$u_t=e^{\mfm^-t}w_t$, prove \eqref{eq:Orlicz_bound}.
\end{proof}

\begin{remark}\label{rem:small_charge_boundedness}
When $\nu$ is supported on sufficiently small charges, the stronger
regularity of the corresponding GMC can also be used to derive
$L^\infty$ bounds for the remainder with bounded initial
data.
This follows from \eqref{eq:Orlicz_tail_comparison} with $R=0$
and \eqref{eq:small_charge_potential_bound}, since $Z_t=0$.
We do not pursue a separate $L^\infty$ theory or try to
optimise the relevant charge range here.
\end{remark}

\begin{lemma}[Moment and Besov bounds]\label{lem:Besov_bound}
There exist $q\in(p',\infty)$ and $\eta\in(\kappa,1)$, depending only on
$p,\kappa,M$, such that, for
$\bmu\in\CD_\nu^\zeta$ and $u_0\in C(\T^2)$,
the solution $u$ from Lemma \ref{lem:smooth_existence} satisfies
\begin{equation}\label{eq:Besov_bound}
 \|u\|_{C_tL^M_x}
 +\|u\|_{E_{\eta,q}}
 +\|u\|_{L^2_tH^1_x}
 \lesssim_{a,\nu(\mfK),T,\mfm^-,p,\kappa,M}
 1+\|u_0\|_{L^M}
 +\|\bmu\|_{\CE_T}.
\end{equation}
For the same $q$ and $\eta$, every $z\in C_tL^M_x\cap L^2_tH^1_x$
satisfies the interpolation estimate
\begin{equation}\label{eq:remainder_dyadic_interpolation}
 \|z\|_{E_{\eta,q}}^q
 \lesssim_{p,\kappa,M}\|z\|_{C_tL^M_x}^{q-2}\|z\|_{L^2_tH^1_x}^2.
\end{equation}
\end{lemma}

\begin{proof}
Let $\bar u$ be the solution driven by the same driver $\bmu$ and with
$\bar u_0=0$.  Monotonicity and classical Kato's inequality imply the pointwise bound
\[
 |u_t-\bar u_t|
 \leq e^{t(\Delta-\mfm)}|u_0|.
\]
The Orlicz estimate of Lemma \ref{lem:Orlicz_bound} and the
embedding $\exp(L)\hookrightarrow L^M$
therefore yield the $C_tL^M_x$ bound.
The energy estimate \eqref{eq:energy_bound} and
\eqref{eq:driver_TV_bound} with \eqref{eq:charge_enhancement_embedding} yield the analogous $L^2_tH^1_x$ bound.
It remains to prove \eqref{eq:remainder_dyadic_interpolation} and apply it to $z=u$.

By \eqref{eq:M_choice}, $\kappa p'+2(p'-2)/M<2$, so we may choose
$q>p'$ sufficiently close to $p'$ that
\[
 \eta:=\frac{2}{q}-\frac{2}{M}\left(1-\frac{2}{q}\right)\in(\kappa,1).
\]
Write $Q=[0,T]\times\T^2$ and let $\Delta_j$ be the spatial Fourier
multiplier with symbol $\chi_j$, where $(\chi_j)_{j\geq0}$ is a smooth
inhomogeneous dyadic partition of unity, with $\chi_0$ supported near
the origin and $\chi_j$ supported on $|k|\asymp 2^j$ for $j\geq1$.
Bernstein's inequality implies
$\|\Delta_j z\|_{L^\infty(Q)}\lesssim 2^{2j/M}\|z\|_{C_tL^M_x}$.
Since $\eta q+2(q-2)/M=2$, we obtain
\[
 2^{j\eta q}\|\Delta_j z\|_{L^q(Q)}^q
 \leq 2^{j\eta q}\|\Delta_j z\|_{L^\infty(Q)}^{q-2}
       \|\Delta_j z\|_{L^2(Q)}^2
 \lesssim \|z\|_{C_tL^M_x}^{q-2}\,2^{2j}\|\Delta_j z\|_{L^2(Q)}^2.
\]
Summing over $j\geq0$ implies \eqref{eq:remainder_dyadic_interpolation}
by the dyadic norm characterisation of $E_{\eta,q}=L^q_tB^\eta_{q,q,x}$ and $H^1=B^1_{2,2}$.
Taking $z=u$ concludes the proof of \eqref{eq:Besov_bound}.
\end{proof}

\begin{lemma}[Lipschitz continuity in the initial condition]
\label{lem:initial_stability}
Let $\bmu\in\CD_\nu^\zeta$ and let $u,v$ be solutions
with initial conditions $u_0,v_0\in C(\T^2)$.  Then
\begin{equation}\label{eq:EH_stability}
 \|u-v\|_{E_{\kappa,p'}}
 +\|u-v\|_{L^2_tH^1_x}
 \lesssim_{p,\kappa,M,T,\mfm^-}
 \|u_0-v_0\|_{L^M}.
\end{equation}
Moreover, for every $r\in[1,\infty)$ and $t\in[0,T]$,
\begin{equation}\label{eq:exp_L1}
 \|u_t-v_t\|_{L^r}
 \leq e^{t\mfm^-}\|u_0-v_0\|_{L^r},
 \qquad
 \|u_t-v_t\|_{\exp(L)}
 \leq e^{t\mfm^-}\|u_0-v_0\|_{\exp(L)}.
\end{equation}
\end{lemma}

\begin{proof}
Set $z=u-v$.  Monotonicity and classical Kato's inequality imply $\CL|z|\leq0$ and thus pointwise
\[
 |z_t|\leq e^{t(\Delta-\mfm)}|z_0|,
\]
which implies \eqref{eq:exp_L1}. (For this, note that the heat semigroup is contractive on $L^r$ and on $\exp(L)$ by the definition \eqref{eq:exp_L_norm} and
Jensen's inequality.)  Testing the difference equation
against $z$ implies
\[
 \|z\|_{L^\infty_tL^2_x}
 +\|z\|_{L^2_tH^1_x}
 \lesssim_{T,\mfm^-}\|z_0\|_{L^2}
 \lesssim_M\|z_0\|_{L^M}.
\]
Combining this estimate and \eqref{eq:exp_L1} for $r=M$ with
\eqref{eq:remainder_dyadic_interpolation} of Lemma~\ref{lem:Besov_bound}
implies $\|z\|_{E_{\eta,q}}\lesssim\|z_0\|_{L^M}$.
The embedding $E_{\eta,q}\hookrightarrow E_{\kappa,p'}$ then yields
\eqref{eq:EH_stability}.
\end{proof}

\begin{lemma}\label{lem:L1_cont_measures}
Let $\lambda_n,\lambda$ be finite signed measures on
$[0,T]\times\T^2$.  Assume that $\lambda_n\to\lambda$ weakly as measures
and that there is an increasing $\omega\colon(0,T]\to\R_+$ with
$\omega(h)\to0$ as $h\downarrow0$ such that
\begin{equation}\label{eq:temp_bound}
 \sup_n|\lambda_n|([s,t]\times\T^2)\leq\omega(t-s)
\end{equation}
for every $0\leq s<t\leq T$.
\begin{enumerate}[label=(\roman*)]
\item\label{pt:subint_conv} $\lambda$ satisfies the same bound \eqref{eq:temp_bound}, and
$\lambda_n\to\lambda$ weakly as measures on
$[s,t]\times\T^2$ for every $0\leq s<t\leq T$.
\item \label{pt:heat_conv}
$\int_0^t e^{(t-r)(\Delta-\mfm)}
 \lambda_n(\mrd r)$ exists in $L^1$ for all $0<t\leq T$ as the limit of $\int_0^s e^{(t-r)(\Delta-\mfm)}
 \lambda_n(\mrd r)$ as $s\uparrow t$,
 likewise for $\lambda$, and
\begin{equation}\label{eq:heat_lambda_conv}
 \lim_{n\to\infty}\sup_{0<t\leq T}
 \Big\|
 \int_{0}^{t}e^{(t-r)(\Delta-\mfm)}
 (\lambda_n-\lambda)(\mrd r)
 \Big\|_{L^1}
 = 0.
\end{equation}
\end{enumerate}
\end{lemma}

\begin{proof}
\ref{pt:subint_conv}
By lower semi-continuity of total variation on (relatively)
open sets under weak convergence and \eqref{eq:temp_bound},
$|\lambda|$ gives zero mass to every time slice.
Lower semi-continuity over
$(s,t)\times\T^2$ thus implies
\(
 |\lambda|([s,t]\times\T^2)\leq\omega(t-s)
\), i.e. $\lambda$ satisfies \eqref{eq:temp_bound}.
The claimed weak convergence on subintervals now follows from weak convergence over $[0,T]\times\T^2$ and the common temporal bound \eqref{eq:temp_bound}.

\ref{pt:heat_conv}
Let $p_t^{\mfm}$ be the kernel of $e^{t(\Delta-\mfm)}$ for $t>0$.  For $0<h\leq T$, choose
$\chi_h\in C^\infty(\R;[0,1])$ with $\chi_h=0$ on $(-\infty,h/2]$ and
$\chi_h=1$ on $[h,\infty)$.
Define the truncated kernel
\[
 q_h(s,x)=
 \begin{cases}
  0 & \text{if }s\leq h/2,\\
  \chi_h(s)p_s^{\mfm}(x) & \text{if }s>h/2
 \end{cases}
\]
and its convolution with \(\lambda_n\)
\[
 V_{n,h}(t,x)=\int q_h(t-r,x-y)\lambda_n(\mrd r,\mrd y).
\]
The bound \eqref{eq:temp_bound} implies that $\sup_{n,t} \|V_{n,h}(t)-V_{n,h'}(t)\|_{L^1}\lesssim \omega(h)$ for $0<h'\leq h\leq T$.
The same estimate holds if either or both cutoff functions
$\chi_\ell$, $\ell\in\{h,h'\}$, are replaced by
$\mathbf{1}_{[\ell,\infty)}$,
since the difference of the cutoffs is bounded by one
and supported in $[0,h]$.
This proves that $\int_0^t e^{(t-r)(\Delta-\mfm)}
 \lambda_n(\mrd r)$ is in $L^1$ in the claimed sense.
 Replacing $\lambda_n$ by $\lambda$, the same conclusion holds for $\lambda$ by part \ref{pt:subint_conv}.
 Furthermore
\begin{equation}\label{eq:heat_trunc}
 \sup_n\sup_{0<t\leq T}
 \Big\|
 \int_{[0,t]}e^{(t-r)(\Delta-\mfm)}\lambda_n(\mrd r)
 -V_{n,h}(t)
 \Big\|_{L^1}
 \lesssim\omega(h).
\end{equation}
 Replacing $\lambda_n$ by $\lambda_n-\lambda$ and $\omega$ by $2\omega$ in \eqref{eq:temp_bound},
  we may assume $\lambda=0$.
For fixed $h$, the family
$\{(r,y)\mapsto q_h(t-r,x-y):(t,x)\in[0,T]\times\T^2\}$ is compact in
$C([0,T]\times\T^2)$.
Since
\(\lim_{n\to\infty}\lambda_n = 0\) weakly and \(\sup_n\|\lambda_n\|_{\TV}<\infty\), weak
convergence is uniform over this compact family (this follows by identifying $\CM$ as the dual of $C([0,T]\times\T^2)$ and using a finite covering argument),
thus
$\lim_{n\to\infty}\sup_t\|V_{n,h}(t)\|_{L^1} = 0$.
Now taking $n\to\infty$ and then
$h\downarrow0$ in \eqref{eq:heat_trunc} implies \eqref{eq:heat_lambda_conv}.
\end{proof}

\begin{theorem}[Remainder equation]\label{thm:remainder}
Define
\begin{equation}\label{eq:bar_Y_def}
 \CX=L^M(\T^2)\times\CD_\nu,
 \qquad
 \CY=C_tL^M_x\cap E_{\kappa,p'},
 \qquad
 \bar\CY=\CY\cap L^2_tH^1_x.
\end{equation}
Equip $L^M$ with its norm topology, $\CD_\nu$ with the weak topology
of $\CE_T$, and $\CY$ and $\bar\CY$ with their respective sum norms.
The classical solution map
\[
 S\colon C(\T^2)\times\CD_\nu^\zeta\to C([0,T]\times\T^2)
\]
from Lemma~\ref{lem:smooth_existence} extends uniquely to a sequentially
continuous map
\[
 S\colon\CX\to\CY.
\]
The function
$u = S(u_0,\bmu)$ is the unique weak solution in the sense of Definition~\ref{def:solution} with initial condition $u_0$ and driver $\bmu$.
For every fixed $\bmu\in\CD_\nu$,
\begin{equation}\label{eq:initial_stability}
 \|S(u_0,\bmu)-S(v_0,\bmu)\|_{\bar\CY}
 \lesssim\|u_0-v_0\|_{L^M},
\end{equation}
with a constant independent of $\bmu$.
The bounds \eqref{eq:exp_L1} also hold for these two solutions;
we allow the norms to take the value $+\infty$,
so each estimate in \eqref{eq:exp_L1} gives a finite bound whenever the initial difference
$u_0-v_0$ belongs to the corresponding space, $L^r$ or $\exp(L)$.

The bound \eqref{eq:Besov_bound} holds for $u$, so $S$ maps norm-bounded
subsets of $\CX$ to bounded subsets of $\bar\CY$.  Moreover, for every
$t\in[0,T]$,
\begin{equation}\label{eq:extended_entropy_bound}
 \int_\mfK\int_{[0,t]\times\T^2}
 |\alpha J_{\bmu}u|e^{\alpha J_{\bmu}u}
 \mrd\mu_\alpha\nu(\mrd\alpha)
 \leq
 \frac12\|u_0\|_{L^2}^2
 -\mfm\int_0^t\|u_s\|_{L^2}^2\mrd s
 +2e^{-1}\bar\mu([0,t]\times\T^2).
\end{equation}
Finally, if $u_0\in\exp(L)$, then \eqref{eq:Orlicz_bound} also holds.
\end{theorem}

\begin{remark}\label{rem:weak_topology_bounded}
The Banach space $\CE_T$ is separable and reflexive, and
its dual is separable.  Hence its weak topology is metrizable on norm-bounded
sets.
Since weakly convergent sequences are norm bounded by the uniform boundedness principle,
sequential continuity in Theorem \ref{thm:remainder}
is therefore equivalent to continuity on bounded subsets of $\CX$.
\end{remark}

\begin{proof}[Proof of Theorem~\ref{thm:remainder}]
Fix $(u_0,\bmu)\in\CX$.  We approximate the initial condition $u_0\in L^M$
and the driver $\bmu\in\CD_\nu$ by taking
\begin{equation}\label{eq:driver_weak_convergence}
 u_0^n\in C(\T^2),\quad u_0^n\to u_0\text{ in }L^M,
 \qquad
 \bmu^n\in\CD_\nu^\zeta,\quad
 \bmu^n\to\bmu\text{ weakly in }\CE_T.
\end{equation}
We will show that the classical solutions
$u^n=S(u_0^n,\bmu^n)\in C([0,T]\times\T^2)$ from
Lemma~\ref{lem:smooth_existence} converge in $\CY$ to a weak solution
$u$ with initial condition $u_0$ and driver $\bmu$.
We first extract a weakly convergent subsequence of the forcing
measures $F^n$ defined by \eqref{eq:forcing_measure} for $u^n$ and
$\bmu^n$.  Lemma~\ref{lem:L1_cont_measures} then implies convergence
of $u^n$ in $C_tL^1_x$ along this subsequence.
We then upgrade this to convergence in $\CY$ and use it to identify the weak
limit $\widetilde F$ of $F^n$ as the forcing measure for $u$ and $\bmu$.

\medskip
\noindent\textbf{Step 1. Compactness of forcing measures.}
For $0\leq s\leq t\leq T$ write $Q_{s,t}=[s,t]\times\T^2$ and $Q=Q_{0,T}$.
Recall from \eqref{eq:joint_driver_measure} and \eqref{eq:aggregate_measure}
that the joint measure $\sfM_n=\sfM_{\bmu^n}$ on $\mfK\times Q$ and
its marginal $\bar\mu^n$ on $Q$ are given by
\(
 \sfM_n(\mrd\alpha,\mrd r,\mrd x)=\nu(\mrd\alpha)\mu_\alpha^n(\mrd r,\mrd x)
 \) and \(
 \bar\mu^n(A)=\sfM_n(\mfK\times A)
\)
for every Borel set $A\subset Q$.  Set
\[
 w_n(\alpha,r,x)=\alpha u^n(r,x),\qquad
 F^n(A)=-\int_{\mfK\times A}\alpha e^{w_n}\mrd\sfM_n.
\]
Each $u^n$ is a weak solution with driver $\bmu^n$.
Indeed, Lemma~\ref{lem:Besov_bound} implies $u^n\in\bar\CY$, so by Remark \ref{rem:J_mu_Holder} we have $w_n=\alpha J_{\bmu^n}u^n$ $\sfM_n$-a.e.
Since $u^n\in C(Q)$ and $Q$ is compact, $\|u^n\|_\infty<\infty$ for
each $n$.  Thus $|\alpha|e^{w_n}\leq
\overline\alpha e^{\overline\alpha\|u^n\|_\infty}$ is integrable
with respect to $\sfM_n$, as required in \eqref{eq:forcing_integrability}.
Integrating \eqref{eq:u_PDE} for $u^n$ against $\phi\in C^{1,2}(Q_{s,t})$
gives \eqref{eq:weak_solution} for $0<s<t$.
The case $s=0$ follows by continuity of $u^n$ and dominated convergence,
since $\bar\mu^n(\{0\}\times\T^2)=0$.

By \eqref{eq:driver_weak_convergence} and the uniform boundedness
principle
\begin{equation}\label{eq:uniform_bound_drivers}
\sup_n\|\bmu^n\|_{\CE_T}<\infty
.
\end{equation}
Testing the aggregate measures $\bar\mu^n$ against the spatial constant $1$
and applying H\"older's inequality in time, we obtain
\begin{equation}\label{eq:aggregate_time_modulus}
 \bar\mu^n(Q_{s,t})
 =\int_s^t\scal{\bar\mu^n_r,1}\mrd r
 \lesssim (t-s)^{1/p'}\|\bar\mu^n\|_{E_{-\kappa,p}}
 \lesssim (t-s)^{1/p'}.
\end{equation}
Here $r\mapsto\bar\mu^n_r$ denotes the $B^{-\kappa}_{p,p}$-valued
representative of $\bar\mu^n$ in \eqref{eq:test_def}.
The last bound
follows from \eqref{eq:aggregate_measure_bound} and
\eqref{eq:charge_enhancement_embedding}.

Also $\sup_n\|u_0^n\|_{L^M}<\infty$, so \eqref{eq:Besov_bound} bounds
$u^n$ uniformly in $\bar\CY$.  Since $M\geq2$, both
$\|u_0^n\|_{L^2}^2$ and $\int_0^T\|u^n_r\|_{L^2}^2\mrd r$
are uniformly bounded.  Together with the bound on $\bar\mu^n(Q)$
in \eqref{eq:aggregate_time_modulus}, the entropy estimate
\eqref{eq:entropy_bound} at $t=T$ implies
\begin{equation}\label{eq:vn_unif_bound}
 \sup_n\Big(\|u^n\|_{\bar\CY}
 +\int_{\mfK\times Q}|w_n|e^{w_n}\mrd\sfM_n\Big)<\infty.
\end{equation}
For $R>1$, split the integral of $|\alpha|e^{w_n}$ over
$\mfK\times Q_{s,t}$ according to whether $e^{w_n}\leq R$ or
$e^{w_n}>R$.  On the latter set $w_n>\log R$, so
\begin{equation}\label{eq:Fn_modulus}
 |F^n|(Q_{s,t})
 \leq \overline\alpha R\bar\mu^n(Q_{s,t})
 +\frac{\overline\alpha}{\log R}\int_{\mfK\times Q}|w_n|e^{w_n}\mrd\sfM_n
 \lesssim R(t-s)^{1/p'}+\frac1{\log R}.
\end{equation}
The implicit constant is independent of $n,s,t,R$.  Thus the
total variation measures $|F^n|$ satisfy \eqref{eq:temp_bound} with
\begin{equation}\label{eq:omega_def}
\omega(h)=C\inf_{R>1}\left(Rh^{1/p'}+\frac1{\log R}\right),
 \qquad 0<h\leq T.
\end{equation}
Taking $R$ large and then $h$ small shows that $\omega(h)\to0$ as
$h\downarrow0$.

In particular, $\sup_n|F^n|(Q)\leq\omega(T)$.
Since $C(Q)$ is separable,
the Banach--Alaoglu theorem and the identification
$\CM(Q)=C(Q)^*$ by the Riesz representation theorem yield a subsequence, still indexed by $n$,
and a finite signed measure $\widetilde F$ on $Q$ such that
\[
 \lim_{n\to\infty}\int_Q\phi\mrd F^n
 =\int_Q\phi\mrd\widetilde F
 \qquad\text{for every }\phi\in C(Q).
\]
By Lemma~\ref{lem:L1_cont_measures}\ref{pt:subint_conv}, $\widetilde F$ satisfies the same bound \eqref{eq:temp_bound} as $F^n$.

\medskip
\noindent\textbf{Step 2. Convergence of solutions.}
Let $P_t=e^{t(\Delta-\mfm)}$.  By Lemma~\ref{lem:mild}, for $0<t\leq T$,
\[
 u^n_t=P_t u_0^n+\int_{[0,t]}P_{t-r}F^n(\mrd r).
\]
Since $\sup_{0\leq t\leq T}\|P_t(u_0^n-u_0)\|_{L^1}
\leq e^{T\mfm^-}\|u_0^n-u_0\|_{L^1}\to0$,
Lemma~\ref{lem:L1_cont_measures}\ref{pt:heat_conv} with
$\lambda_n=F^n$, $\lambda=\widetilde F$ and $\omega$ from \eqref{eq:omega_def} implies
\begin{equation}\label{eq:CtL1_driver_conv}
 u^n\to u\quad\text{in }C_tL^1_x,\qquad
 u_t=P_t u_0+\int_{[0,t]}P_{t-r}\widetilde F(\mrd r).
\end{equation}
By Lemma~\ref{lem:L1_cont_measures}\ref{pt:subint_conv},
$|\widetilde F|(\{0\}\times\T^2)=0$, so $u(0)=u_0$.

To deduce $u^n\to u$ in $C_tL^M_x$, we control the tails
$(|u_t^n|-R)^+$ in $L^M_x$ uniformly in $t$.
We first compare $u^n$
with $v^n=S(v_0,\bmu^n)$ for a fixed $v_0\in C(\T^2)$.
By Lemma~\ref{lem:initial_stability} and the Orlicz bound
\eqref{eq:Orlicz_bound},
\begin{equation}\label{eq:wn_unif_bound}
 \|u^n-v^n\|_{C_tL^M_x}\leq e^{T\mfm^-}\|u_0^n-v_0\|_{L^M},
 \qquad
 C_{v_0}:=\sup_n\|v^n\|_{C_tL^{2M}_x}<\infty,
\end{equation}
where we used $\exp(L)\hookrightarrow L^{2M}$.
For $R>0$ define the truncation function $T_R(z)=(-R)\vee(z\wedge R)$.  Since
$|z-T_R(z)|=(|z|-R)^+$, we have
\[
 |u^n-T_R(u^n)|\leq |u^n-v^n|+(|v^n|-R)^+
 \leq |u^n-v^n|+R^{-1}|v^n|^2.
\]
Consequently, using \eqref{eq:wn_unif_bound} and $u^n_0\to u_0$ in $L^M$,
\[
 \limsup_{n\to\infty}\|u^n-T_R(u^n)\|_{C_tL^M_x}
 \leq e^{T\mfm^-}\|u_0-v_0\|_{L^M}+R^{-1}C_{v_0}^2.
\]
The right-hand side can be made arbitrarily small by first choosing
$v_0$ close to $u_0$ in $L^M$ and then taking $R$ large.
For fixed $R$, the map $T_R$ is
$1$-Lipschitz and takes values in $[-R,R]$, hence,
by \eqref{eq:CtL1_driver_conv},
\[
 \|T_R(u^n)-T_R(u^k)\|_{C_tL^M_x}^M
 \leq (2R)^{M-1}\|u^n-u^k\|_{C_tL^1_x}\to 0
\]
as $n,k\to\infty$.
The triangle inequality now shows
that $u^n$ is Cauchy in $C_tL^M_x$
and its limit there is $u$.

To conclude that $u^n\to u$ in $\CY$, it remains to prove convergence in $E_{\kappa,p'}$.
Applying \eqref{eq:remainder_dyadic_interpolation} from Lemma~\ref{lem:Besov_bound}
to $z=u^n-u^k$ and using the uniform
$L^2_tH^1_x$ bound in \eqref{eq:vn_unif_bound}, we obtain, as $n,k\to\infty$
\[
 \|u^n-u^k\|_{E_{\eta,q}}^q
 \lesssim \|u^n-u^k\|_{C_tL^M_x}^{q-2}\to 0,
\]
since $q>2$.  The limit of $u^n$ in $E_{\eta,q}$ agrees with its
$C_tL^M_x$ limit $u$ as a distribution on $(0,T)\times\T^2$.
As $E_{\eta,q}\hookrightarrow E_{\kappa,p'}$, we have proved
\begin{equation}\label{eq:un_conv_E}
 u^n\to u\quad\text{in }\CY.
\end{equation}

\medskip
\noindent\textbf{Step 3. Identification of the forcing.}
For the limiting driver $\bmu$, write $\sfM=\sfM_{\bmu}$ and
$\bar\mu(A)=\sfM(\mfK\times A)$ as in Step~1.
For $R>1$ define the truncated functions
\[
 H_R(\alpha,z)=\alpha(e^{\alpha z}\wedge R),
 \qquad G_R(\alpha,z)=(|\alpha z|e^{\alpha z})\wedge R.
\]
For $B\in\{H_R,G_R,1\}$, define finite signed measures on $Q$ by
\[
 \lambda_n^B(A)=\int_{\mfK\times A}B(\alpha,J_{\bmu^n}u^n)\mrd\sfM_n,
 \qquad
 \lambda^B(A)=\int_{\mfK\times A}B(\alpha,J_{\bmu}u)\mrd\sfM
\]
for every Borel set $A\subset Q$.  In particular,
$\lambda_n^1=\bar\mu^n$ and $\lambda^1=\bar\mu$.
We claim that for every $\phi\in C^\infty(Q)$,
\begin{equation}\label{eq:weak_conv_trunc}
 \int_Q\phi\mrd\lambda_n^B
 \to
 \int_Q\phi\mrd\lambda^B.
\end{equation}

Indeed, $C_R:=\sup_{\alpha\in\mfK}\Lip(B(\alpha,\cdot))<\infty$
since $|\alpha|\leq\overline\alpha$ and both $y\mapsto e^y\wedge R$ and
$y\mapsto (|y|e^y)\wedge R$ are globally Lipschitz.
By the Lipschitz bound and linearity of $J_{\bmu^n}$,
\[
 \begin{aligned}
 &\Big|\int_Q\phi\mrd\lambda_n^B
   -\int_{\mfK\times Q}\phi B(\alpha,J_{\bmu^n}u)\mrd\sfM_n\Big|
 =\Big|\int_{\mfK\times Q}\phi
   \bigl[B(\alpha,J_{\bmu^n}u^n)-B(\alpha,J_{\bmu^n}u)\bigr]\mrd\sfM_n\Big|\\
 &\quad\leq C_R\|\phi\|_\infty\|J_{\bmu^n}(u^n-u)\|_{L^1(\sfM_n)}
 \lesssim_R \Big(\sup_k\|\bmu^k\|_{\CE_T}\Big)
   \|\phi\|_\infty\|u^n-u\|_{E_{\kappa,p'}}\to 0.
 \end{aligned}
\]
The last inequality follows from \eqref{eq:J_bound} and
\eqref{eq:charge_enhancement_embedding}, and the convergence follows from
\eqref{eq:un_conv_E} and \eqref{eq:uniform_bound_drivers}.
We now pass to the limit in the driver with $u$ fixed.
Lemma~\ref{lem:commutativity} implies
\[
 \int_{\mfK\times Q}\phi B(\alpha,J_{\bmu^n}u)\mrd\sfM_n
 =\int_\mfK\scal{\mu^n_\alpha,\phi B(\alpha,u)}_{E_{-\kappa,p}\times E_{\kappa,p'}}
 \nu(\mrd\alpha).
\]
Here $\alpha\mapsto\phi B(\alpha,u)$ belongs to
$L^{p'}(\nu;E_{\kappa,p'})$, while $\bmu^n\to\bmu$ weakly in
$L^p(\nu;E_{-\kappa,p})$ by \eqref{eq:charge_enhancement_embedding}.
Thus the right-hand side converges to the same pairing with
$\mu_\alpha$ in place of $\mu^n_\alpha$, which equals
$\int_Q\phi\mrd\lambda^B$ by Lemma~\ref{lem:commutativity}.
This proves \eqref{eq:weak_conv_trunc}.

By \eqref{eq:aggregate_time_modulus},
\[
 |\lambda_n^B|(Q_{s,t})\leq\|B\|_\infty\bar\mu^n(Q_{s,t})
 \lesssim_R \Big(\sup_k\|\bmu^k\|_{\CE_T}\Big)(t-s)^{1/p'}.
\]
In particular,
$\sup_n|\lambda_n^B|(Q)<\infty$, so \eqref{eq:weak_conv_trunc} extends
by density to $\phi\in C(Q)$.  Lemma~\ref{lem:L1_cont_measures}\ref{pt:subint_conv}
applied to $\lambda_n^B$ and $\lambda^B$ now gives
$\lambda_n^B(Q_{0,t})\to\lambda^B(Q_{0,t})$ for $0<t\leq T$.
At $t=0$ both integrals vanish since $\lambda_n^B\ll\bar\mu^n$,
$\lambda^B\ll\bar\mu$ and
$\bar\mu^n(Q_{0,0})=\bar\mu(Q_{0,0})=0$.

For $B=1$ this gives $\bar\mu^n(Q_{0,t})\to\bar\mu(Q_{0,t})$.
Also $u_0^n\to u_0$ in $L^2$ and $u^n\to u$ in $C_tL^2_x$ since $M\geq2$.
Thus the entropy bound \eqref{eq:entropy_bound} for $u^n$ yields
\[
 \lambda^{G_R}(Q_{0,t})=\lim_{n\to\infty}\lambda_n^{G_R}(Q_{0,t})
 \leq \frac12\|u_0\|_{L^2}^2
 -\mfm\int_0^t\|u_s\|_{L^2}^2\mrd s+2e^{-1}\bar\mu(Q_{0,t}).
\]
Set $w(\alpha,r,x)=\alpha(J_{\bmu}u)(\alpha,r,x)$.
Since $G_R(\alpha,J_{\bmu}u)=(|w|e^w)\wedge R$,
letting $R\to\infty$ implies \eqref{eq:extended_entropy_bound} by
monotone convergence.  Since $|\alpha|e^w\leq
\overline\alpha(1+|w|e^w)$, this also proves the integrability
condition \eqref{eq:forcing_integrability} for $u$.

It remains to identify $\widetilde F$ with the measure
$F(A)=-\int_{\mfK\times A}\alpha e^w\mrd\sfM$ for Borel $A\subset Q$.
The truncated forcing measures are $-\lambda_n^{H_R}$ and
$-\lambda^{H_R}$.  As in \eqref{eq:Fn_modulus},
\[
 |F^n+\lambda_n^{H_R}|(Q)
 \leq\int_{\{e^{w_n}>R\}}|\alpha|e^{w_n}\mrd\sfM_n
 \leq\frac{\overline\alpha}{\log R}
 \int_{\mfK\times Q}|w_n|e^{w_n}\mrd\sfM_n
 \lesssim\frac1{\log R}.
\]
Likewise $|F+\lambda^{H_R}|(Q)\lesssim 1/\log R$ by
\eqref{eq:extended_entropy_bound}.  For $\phi\in C(Q)$, taking
$n\to\infty$ and using \eqref{eq:weak_conv_trunc} with $B=H_R$ implies
\[
 \left|\int_Q\phi\mrd\widetilde F-\int_Q\phi\mrd F\right|
 \lesssim\frac{\|\phi\|_\infty}{\log R}.
\]
Letting $R\to\infty$ proves $\widetilde F=F$.

By Lemma~\ref{lem:L1_cont_measures}\ref{pt:subint_conv} and
\eqref{eq:Fn_modulus}, $F^n$ converges weakly to $F$ on every
$Q_{s,t}$ with $0\leq s<t\leq T$.  Thus for $\phi\in C^{1,2}(Q_{s,t})$
the forcing term $-\int_{Q_{s,t}}\phi\mrd F^n$ on the right-hand side
of \eqref{eq:weak_solution} converges to $-\int_{Q_{s,t}}\phi\mrd F$.
By $u^n\to u$ in $C_tL^M_x$ we can also pass to the limit in
the integral $\int_{Q_{s,t}}u^n(\partial_r+\Delta-\mfm)\phi\mrd x\mrd r$
and the boundary terms $\scal{u^n_t,\phi_t}_{\T^2}-\scal{u^n_s,\phi_s}_{\T^2}$.
Thus $u$ is a weak solution with initial condition
$u_0$ and driver $\bmu$ in the sense of Definition \ref{def:solution}.

\medskip
\noindent\textbf{Step 4. Extension and sequential continuity.}
For any sequence $u^n=S(u_0^n,\bmu^n)$
with data satisfying \eqref{eq:driver_weak_convergence},
Steps~1-3 yield a subsequence
converging in $\CY$ to a weak solution $u$ with data $(u_0,\bmu)$.
By Proposition~\ref{prop:uniqueness} all these limits coincide,
hence the whole sequence $u^n$
converges to $u$ in $\CY$.  Since $C(\T^2)\times\CD_\nu^\zeta$ is norm dense in $\CX$,
this defines $S(u_0,\bmu):=\lim_n S(u_0^n,\bmu^n)$ in $\CY$ for
every $(u_0,\bmu)\in\CX$.
Sequential continuity of \(S\) on \(\mathcal X\) now follows by a standard diagonal argument using the norm density of \(C(\mathbb T^2)\times\mathcal D_\nu^\zeta\) in \(\mathcal X\).

\medskip
\noindent\textbf{Step 5. Estimates.}
We proved the entropy bound \eqref{eq:extended_entropy_bound} in Step~3.
It remains to prove the moment and Besov bounds \eqref{eq:Besov_bound},
the stability estimates \eqref{eq:initial_stability} and \eqref{eq:exp_L1},
and the Orlicz bound
\eqref{eq:Orlicz_bound} when $u_0\in\exp(L)$.

Fix $u_0,v_0\in L^M$ and $\bmu\in\CD_\nu$.  Choose
$\bmu^n\in\CD_\nu^\zeta$ converging to $\bmu$ in \emph{norm} in $\CE_T$.
For $n\geq1$, set $u_0^n=e^{\Delta/n}u_0$ and $v_0^n=e^{\Delta/n}v_0$.
These smooth initial conditions converge to $u_0$ and $v_0$,
respectively, in $L^M$.  Step~4 therefore yields
\[
 u^n:=S(u_0^n,\bmu^n)\to u:=S(u_0,\bmu),\qquad
 v^n:=S(v_0^n,\bmu^n)\to v:=S(v_0,\bmu)
 \quad\text{in }\CY.
\]

For $Z=E_{\eta,q}$ or $L^2_tH^1_x$,
the norm $\|\cdot\|_Z$ is lower semicontinuous with respect to convergence in $\CY$ due to reflexivity of $Z$ and uniqueness of distributional limits.
Applying this to $u^n$ proves \eqref{eq:Besov_bound} for $u$, since
$\|u_0^n\|_{L^M}\to\|u_0\|_{L^M}$ and
$\|\bmu^n\|_{\CE_T}\to\|\bmu\|_{\CE_T}$.
For $u^n-v^n$, Lemma~\ref{lem:initial_stability} with $r=M$ yields
\[
 \|u-v\|_{\bar\CY}
 \leq\liminf_{n\to\infty}\|u^n-v^n\|_{\bar\CY}
 \lesssim\|u_0-v_0\|_{L^M},
\]
which proves \eqref{eq:initial_stability}.

Finally, let $X=L^r(\T^2)$ for $1\leq r<\infty$ or $X=\exp(L)$.
By Jensen's inequality and \eqref{eq:exp_L_norm}, the heat semigroup
is contractive on $X$.  In particular
\(
 \|u_0^n-v_0^n\|_X
 \leq\|u_0-v_0\|_X
\).
For each $t\in[0,T]$, $u_t^n-v_t^n\to u_t-v_t$ in $L^1$.
Lower semi-continuity of $\|\cdot\|_X$ under $L^1$ convergence
(Fatou's lemma for $L^r$ and Remark~\ref{rem:Orlicz_lower_semi_cont}
for $\exp(L)$) and \eqref{eq:exp_L1} for $u^n,v^n$ therefore imply
\[
 \|u_t-v_t\|_X
 \leq\liminf_{n\to\infty}\|u_t^n-v_t^n\|_X
 \leq e^{t\mfm^-}\|u_0-v_0\|_X
 \qquad\text{whenever }u_0-v_0\in X.
\]
If $u_0\in\exp(L)$, applying the same lower semi-continuity to
$u_t^n\to u_t$ in $L^1$ and using $\|u_0^n\|_{\exp(L)}\leq\|u_0\|_{\exp(L)}$
in \eqref{eq:Orlicz_bound} yields the claimed exponential Orlicz bound for $u$.
\end{proof}

\section{Construction of the Markov process}\label{sec:Markov_construction}

In this section we construct the process from Theorem \ref{thm:main}.  Recall that
$\mfK=\supp\nu$ and $\mfS = \mfC+L^M(\T^2)$ from Definition \ref{def:state}.
Recall that $\rho$ is a smooth spatial mollifier and $\rho^\eps(x)=\eps^{-2}\rho(x/\eps)$ as in Definition \ref{not:wick}.
As in Section \ref{sec:linear_state_space}, let $\xi$ be a space-time white noise on \(\R_+\times\T^2\) defined on a probability space \((\Omega,\CF,\P)\) and let
\((\CF_t^0)_{t\geq0}\) denote its natural filtration.
In this section we augment the
filtration by all $\P$-null events in $\CF$, setting for \(t\geq0\)
\begin{equation}\label{eq:augment}
 \CF_t=\sigma\bigl(\CF_t^0\cup\{A\in\CF:\P(A)=0\}\bigr).
\end{equation}
(We do not change the ambient $\sigma$-algebra $\CF$.)
Recall that $\xi^\eps=\xi*\rho^\eps$ is white in time and smooth in space.
Let \(\chi^\eps\) be the corresponding renormalisation constant from Definition \ref{not:wick}.
For $x\in C^{-\delta}$, let $X^x$ be the corresponding linear process as in \eqref{eq:linear_solution} and, for $x\in\mfC$, let $\bmu^x=(\mu_\alpha^x)_{\alpha\in \mfK}\in\CD_\nu$ be the corresponding GMC driver as in Definition \ref{def:linear_state_space}.
For $x\in C^{-\delta}$, recall also the GMC \(\bmu^{x,n}=(\mu_\alpha^{x,n})_{\alpha\in \mfK}\) from \eqref{eq:linear_charge_GMC} built from the corresponding regularised linear process \(X^{x,n} = X^x*\rho^{\eps_n}\).

In the following, we write $S(u_0,\bmu)$ for the solution map from Theorem \ref{thm:remainder} with initial condition $u_0\in L^M$ and driver $\bmu\in\CD_\nu$.
By uniqueness in Theorem \ref{thm:remainder}, the solution maps obtained on different finite time intervals are compatible, and we write \(S(u_0,\bmu)\) for the resulting solution on \(\mathbb R_+\)
whenever $\bmu$ is defined on \(\R_+\times\T^2\).

\begin{lemma}\label{lem:Phi_varphi_n}
For every $\varphi\in C^{-\delta}$ and $n\in\N$, there exists a unique mild solution $\Phi^{\varphi,n}\in C(\R_+\times\T^2)$ to \eqref{eq:regularised_full_equation}.
\end{lemma}

\begin{proof}
The driver $\mu_\alpha^{\varphi,n}$ admits a H\"older-continuous-in-time and smooth-in-space density for every $\varphi\in C^{-\delta}$.
It follows from Lemma~\ref{lem:smooth_existence} that
$\Phi^{\varphi,n}(\xi) = X^{\varphi,n}+S(0,\bmu^{\varphi,n})$
is the unique mild solution to \eqref{eq:regularised_full_equation} with the claimed initial condition.
\end{proof}

For $\varphi\in C^{-\delta}$, let \(\Phi^{\varphi,n}(\xi)\in C(\R_+\times\T^2)\) be the solution from Lemma \ref{lem:Phi_varphi_n}.
Define
\begin{equation}\label{eq:Phi_varphi_def}
\Phi^\varphi_t(\xi)
=
\begin{cases}
\lim_{n\to\infty}\Phi_t^{\varphi,n}(\xi) & \text{if the limit exists in } C^{-\delta},\\
0 & \text{otherwise.}
\end{cases}
\end{equation}

As in Section \ref{sec:linear_state_space}, for $s\geq0$, let $\vartheta_s\xi$ denote
the shifted white noise \((\vartheta_s\xi)(r)=\xi(s+r)\), \(r\geq0\).
It has the same law as $\xi$ and is independent of $\CF_s^0$.
This independence extends to \(\mathcal F_s\), since every event in \(\mathcal F_s\) differs from an event in \(\mathcal F_s^0\) by a \(\mathbb P\)-null set.

We choose the continuous stochastic convolution in \eqref{eq:linear_solution}
as a measurable function of the driving noise, using the same function for
each shifted noise $\vartheta_s\xi$.  (This can be done by extending its
values at non-negative rational times continuously, taking the zero path
if no such extension exists.)
For every fixed $s\geq0$, the map
\begin{equation}\label{eq:Phi_varphi_measurability}
\R_+\times C^{-\delta}\times\Omega \ni (t,\varphi,\omega)
\mapsto \Phi^\varphi_t\bigl((\vartheta_s\xi)(\omega)\bigr) \in C^{-\delta}
\end{equation}
is measurable with respect to
$\CB(\R_+\times C^{-\delta})\otimes\sigma(\vartheta_s\xi)$.
Indeed, this holds for each $\Phi^{\varphi,n}$ by \eqref{eq:linear_charge_GMC},
the representation in the proof of Lemma~\ref{lem:Phi_varphi_n} and
the continuity of $S$ in the norm topologies by Theorem~\ref{thm:remainder}.
Measurability of \eqref{eq:Phi_varphi_measurability}
now follows from \eqref{eq:Phi_varphi_def}, separability of \(C^{-\delta}\), the Cauchy criterion, and measurability of the limit map on $(C^{-\delta})^\N$.

For each $x\in C^{-\delta}$ and $t\geq0$, $X_t^x$ has an
$\CF_t^0$-measurable version by \eqref{eq:linear_solution}.
The augmentation \eqref{eq:augment} ensures that the chosen continuous version of $X^x$
is adapted to $(\CF_t)_{t\geq0}$.  Thus, for $t>0$, the continuous path
$X^{x,n}|_{[0,t]}$ is $\CF_t$-measurable, and so is
$\bmu^{x,n}|_{[0,t]}$ as an $\CE_t$-valued random variable
by \eqref{eq:linear_charge_GMC}.  Applying Lemma~\ref{lem:Phi_varphi_n}
and Theorem~\ref{thm:remainder} on $[0,t]$ shows that $\Phi^{\varphi,n}$
is adapted for every $\varphi\in C^{-\delta}$.
Hence so is $\Phi^\varphi$ by \eqref{eq:Phi_varphi_def}.

\begin{lemma}[Initial condition in $\mfS$]
\label{lem:init_condition_S}
Let $\varphi = x+u_0\in \mfC+L^M = \mfS$.
Then $\P$-almost surely the limit in \eqref{eq:Phi_varphi_def} exists for all $t\geq 0$
and \(\Phi^{\varphi} = X^x+S(u_0,\bmu^x)\) as elements of $C(\R_+,C^{-\delta})$.
\end{lemma}

\begin{proof}
For $n\in\N$ write
\(x^n=x*\rho^{\eps_n}\) and \(u_0^n=u_0*\rho^{\eps_n}\), so that
\(x^n+u_0^n=\varphi^n\).
Then \(X^{x,n}+S(u_0^n,\bmu^{x,n})\)
solves the same equation \eqref{eq:regularised_full_equation} with initial condition \(\varphi^n\),
from which it follows that \(\Phi^{\varphi,n}=X^{x,n}+S(u_0^n,\bmu^{x,n})\) by uniqueness of solutions.

Fix now $T>0$.  By Definition \ref{def:linear_state_space},
\(
\|\bmu^{x,n} - \bmu^x\|_{\CE_T}
\to 0
\)
almost surely.  Moreover
$u_0^n\to u_0$ in $L^M$.  Theorem \ref{thm:remainder} and
\eqref{eq:linear_mollification_convergence} thus imply
\[
 \Phi^{\varphi,n}
 = X^{x,n}+S(u_0^n,\bmu^{x,n})
 \to
 X^x+S(u_0,\bmu^x)
 \quad\text{in }C([0,T],C^{-\delta})
\]
$\P$-almost surely,
from which the conclusion follows by taking the intersection over $T\in\N$.
\end{proof}

\begin{lemma}[Stability of the state set]
\label{lem:state_space_stability}
Let \(x\in\mfC\), \(u_0\in L^M\) and \(\varphi=x+u_0\). Then almost surely, for all \(t\geq0\),
\[
\Phi_t^\varphi=X_t^x+S(u_0,\boldsymbol\mu^x)_t
\in\mfC+L^M=\mfS,
\]
and the right-hand side provides a decomposition of \(\Phi_t^\varphi\).
\end{lemma}

\begin{proof}
Choose $\varphi=x+u_0$ with $x\in\mfC$ and $u_0\in L^M$.  By Theorem
\ref{thm:linear_markov_C}, almost surely,
\(X_t^x\in\mfC\) for all \(t\geq0\).
Theorem \ref{thm:remainder} implies
$S(u_0,\bmu^x)\in C([0,T],L^M)$ for any $T\geq 0$.
Therefore \(\Phi_t^\varphi
 =X_t^x+S(u_0,\bmu^x)_t\in\mfC+L^M=\mfS\)
for all \(t\geq 0\) almost surely
and defines a decomposition of \(\Phi_t^\varphi\).
\end{proof}

We next record the flow/cocycle property.

\begin{lemma}[Flow property]
\label{lem:cocycle}
For all $s,t\geq0$ and $\varphi\in\mfS$,
\(
 \Phi_{s+t}^{\varphi}(\xi)
 =
 \Phi_t^{\Phi_s^\varphi(\xi)}(\vartheta_s\xi)
 \) almost surely.
\end{lemma}

\begin{proof}
Choose a decomposition $\varphi=x+u_0$ and write $u=S(u_0,\bmu^x)$.
By Lemmas~\ref{lem:init_condition_S} and \ref{lem:state_space_stability},
$\Phi^\varphi_s=X^x_s+u_s$ is almost surely a decomposition for all $s\geq0$.
For $s>0$, $\bmu^x|_{[0,s]}$ is the almost sure limit in $\CE_s$ of $\bmu^{x,n}|_{[0,s]}$, which are $\CF_s$-measurable.
By the augmentation \eqref{eq:augment}, $\bmu^x|_{[0,s]}$ is also $\CF_s$-measurable.
Applying Theorem~\ref{thm:remainder} on $[0,s]$,
it follows that
$u_s$ is also $\CF_s$-measurable as an $L^M$-valued random variable.
The same clearly holds for $s=0$.
Thus $(X_s^x,u_s)$ is $\CF_s$-measurable and hence independent of
$\vartheta_s\xi$.

Fix $T>t$.  For every $\eps_n>0$, the identity
\eqref{eq:GMC_restart} implies
\begin{equation}\label{eq:charge_driver_restart_finite_scale}
 \bmu^{X_s^x,n}(\vartheta_s\xi)
 =\tau_s\bmu^{x,n},
\end{equation}
where $\tau_s$ denotes restriction to $[s,s+T]$ followed by translation back
to $[0,T]$.  Restriction and translation are contractions on both
$E_{-\kappa/2,4}$ and $E_{-\kappa,p}$, so $\tau_s$ is a
contraction from $\CE_{s+T}$ to $\CE_T$.
Since \(X_s^x\in\mfC\) almost surely and \(\vartheta_s\xi\) is independent of \(X_s^x\) and has the same law as \(\xi\), we may condition on \(X_s^x\) and use Definition~\ref{def:linear_state_space} to pass to the strong limit in \eqref{eq:charge_driver_restart_finite_scale}, yielding\footnote{As in \eqref{eq:Phi_varphi_measurability}, the map
$(x,\omega)\mapsto\bmu^x((\vartheta_s\xi)(\omega))\in\CE_T$
is $\CB(C^{-\delta})\otimes\sigma(\vartheta_s\xi)$-measurable if we set it to zero
where the sequence $\bmu^{x,n}((\vartheta_s\xi)(\omega))$ fails to converge in $\CE_T$.}
\begin{equation}\label{eq:charge_driver_restart_limit}
 \bmu^{X_s^x}(\vartheta_s\xi)
 =\tau_s\bmu^x
 \quad\text{in }\CE_T
\end{equation}
almost surely.

Note that the construction of \(J_{\bmu}\) in Lemma \ref{lem:J} is compatible with restriction
and time translation, since it is defined by continuity from Lipschitz functions.
Restricting the weak remainder equation for $u$ to
$[s,s+T]$ and translating time therefore shows that
$r\mapsto u_{s+r}$ solves the remainder equation driven by \(\tau_s\bmu^x\) with initial condition $u_s$, i.e. \(u_{s+r}=S(u_s,\tau_s\bmu^x)_r\).
Together with \eqref{eq:linear_restart}, we obtain
\[
\Phi_t^{\Phi_s^\varphi(\xi)}(\vartheta_s\xi)
=X^{X_s^x}_t(\vartheta_s\xi)+S(u_s,\bmu^{X_s^x}(\vartheta_s\xi))_t
=
X^x_{s+t}(\xi)+S(u_s,\tau_s\bmu^x)_t
=
X^x_{s+t}(\xi)+u_{s+t}
=
\Phi^\varphi_{s+t},
\]
where the first equality follows by conditioning on the pair $(X^x_s,u_s)$
and applying Lemma~\ref{lem:init_condition_S} with the independent noise
$\vartheta_s\xi$.
\end{proof}

\begin{theorem}[Markov process]
\label{thm:Markov_process}
Equip $\mfS$ with the topology and $\sigma$-algebra induced from $C^{-\delta}\supset\mfS$. Let $\varphi\in \mfS$.
Then
\begin{equation}\label{eq:state_path_continuity}
 \Phi^\varphi\in C(\R_+,\mfS) \quad \P\text{-almost surely.}
\end{equation}
The family $(\Phi^\varphi)_{\varphi\in\mfS}$ is a time-homogeneous Markov
family on $\mfS$.  Its transition semigroup is
\[
 P_tF(\varphi)=\E[F(\Phi_t^\varphi)]
\]
for bounded Borel $F\colon C^{-\delta} \to\R$, and, for all $s,t\geq0$,
\begin{equation}\label{eq:Markov_property}
 \E\bigl[F(\Phi_{s+t}^\varphi)\mid\CF_s^0\bigr]
 =
 \E\bigl[F(\Phi_{s+t}^\varphi)\mid\CF_s\bigr]
 =P_tF(\Phi_s^\varphi)
 \qquad\P\text{-almost surely}.
\end{equation}
\end{theorem}

\begin{proof}
Choose $\varphi=x+u_0$.  Theorem \ref{thm:linear_markov_C} implies
$X^x\in C([0,T],\mfC)\subset C([0,T],C^{-\delta})$ almost surely, while Theorem
\ref{thm:remainder} implies
$S(u_0,\bmu^x)\in C([0,T],L^M)$.  Since
$L^M\hookrightarrow C^{-\delta}$, the path $\Phi^\varphi$ is continuous in
$C^{-\delta}$.  Lemma \ref{lem:state_space_stability} now implies \eqref{eq:state_path_continuity}.

The measurability of $P_tF$ follows from that of \eqref{eq:Phi_varphi_measurability} with $s=0$.
By Lemma \ref{lem:cocycle},
\[
 F(\Phi_{s+t}^\varphi)
 =F\bigl(\Phi_t^{\Phi_s^\varphi}(\vartheta_s\xi)\bigr).
\]
Since $\Phi_s^\varphi$ is $\CF_s$-measurable and $\vartheta_s\xi$ is
independent of $\CF_s$ with the same law as $\xi$, taking conditional
expectations and using the joint measurability in
\eqref{eq:Phi_varphi_measurability} yields the second equality in \eqref{eq:Markov_property}.
The first equality follows because $\cF_s^0$ and $\cF_s$ differ only by $\P$-null sets.
\end{proof}

\begin{proof}[Proof of Theorem \ref{thm:main}]
Fix a decomposition \(\varphi=x+u_0 \in \mfC+L^M\).
The convergence $\Phi^{\varphi,n}\to\Phi^\varphi$ in $C([0,T],C^{-\delta})$ almost surely was shown in the proof of Lemma \ref{lem:init_condition_S}.
The fact that the limit $\Phi^\varphi$ is a Markov process with the stated properties follows from Theorem \ref{thm:Markov_process}.

It remains to prove convergence in $L^p(\P)$.  Fix $T\in\N$ and write
\[
 u^n=S(u_0*\rho^{\eps_n},\bmu^{x,n}),\qquad u=S(u_0,\bmu^x).
\]
As in the proof of Lemma~\ref{lem:init_condition_S}, Theorem~\ref{thm:remainder}
implies that $u^n\to u$ almost surely in $C_tL^M_x$.
Moreover, by Lemma \ref{lem:Besov_bound} and Definition~\ref{def:linear_state_space},
\begin{equation}\label{eq:regularised_remainder_Lp_bound}
 \sup_{n\geq1}\|u^n\|_{C_tL^M_x}
 \lesssim 1+\|u_0\|_{L^M}+\sup_{n\geq1}\|\bmu^{x,n}\|_{\CE_T}
 \in L^p(\P).
\end{equation}
Since $\|u^n-u\|_{C_tL^M_x}\leq 2\sup_{k\geq1}\|u^k\|_{C_tL^M_x}$ almost surely,
dominated convergence yields $u^n\to u$ in $L^p(\P;C_tL^M_x)$.
Combining this with \eqref{eq:linear_mollification_convergence} for $r=p$
and the embedding $L^M\hookrightarrow C^{-\delta}$ yields
\[
 \Phi^{\varphi,n}=X^{x,n}+u^n\to X^x+u=\Phi^\varphi
 \quad\text{in }L^p(\P;C([0,T],C^{-\delta})).
 \qedhere
\]
\end{proof}

\subsection*{Acknowledgements}
IC\ gratefully acknowledges support from the ERC via the Starting Grant SQGT 101116964.
MH acknowledges the support of the Austrian Science Fund (FWF) grants 10.55776/F1002 and 10.55776/ESP3655326.
The authors are grateful to Giuseppe Cannizzaro and Tommaso Rosati for helpful discussions and informing us of their upcoming work \cite{Cannizzaro_Lyapunov}.

For the purpose of open access, the author has applied a CC BY public copyright licence to any author accepted manuscript arising from this submission.

\subsection*{AI Use Statement}
IC\ used ChatGPT 5.6 and 6 via an EDU subscription during the preparation of this document.
These tools were used via chats for consultation about different topics (e.g. exponential Orlicz spaces, questions of measurability, identifying relevant results from \cite{Oh_Robert_Wang_21_GMC,Kusuoka_Nagoji_25_weighted_exp}, GMC and Gaussian hypercontractivity)
and checking correctness of arguments.
In terms of notable mathematical contributions, ChatGPT 6 suggested the form \eqref{eq:exp_L_norm} of the exponential Orlicz norm, which greatly simplified the proof of Lemma \ref{lem:Orlicz_bound},
and suggested incorporating \eqref{eq:C_GMC_uniform_tail} into the definition of $\mfC$ and the strategy for the proof of Theorem \ref{thm:linear_markov_C}.
Formalisation was conducted by GPT-6.3 Astra via Codex;
the formalisation task found a simpler route to the proof of Theorem \ref{thm:remainder} that we subsequently adopted in the paper.
The authors take full responsibility for the content of this article.

\subsection*{Formalisation}
The main results of this article, all intermediate theorems, propositions
and lemmas, and all remarks except Remark~\ref{rem:linear_markov_construction}
have been formalised in Lean~4.
For Remark~\ref{rem:charge_integrated_GMC}, the formalisation gives an
independent proof of the bounds
\mbox{\eqref{eq:charge_GMC_uniform_bound}--\eqref{eq:charge_GMC_tail_bound}}
and hence of $\nu_{\GFF}(\mfC)=1$.
The more general estimate \eqref{eq:GMC_increment_bound}, obtained
here by Gaussian hypercontractivity, has not been formalised.

\bibliographystyle{plain}
\bibliography{references}

\end{document}